%% file: induced.tex
\documentclass[10pt,a4paper]{amsart}
\usepackage{amsmath,amssymb,mathtools}
\usepackage{graphicx}
\usepackage{thm-restate}
\usepackage[hypertexnames=false]{hyperref}\usepackage[nameinlink,noabbrev]{cleveref}

\theoremstyle{plain}
\newtheorem{theorem}{Theorem}[section]
\newtheorem{lemma}[theorem]{Lemma}
\newtheorem{proposition}[theorem]{Proposition}
\newtheorem{corollary}[theorem]{Corollary}
\theoremstyle{definition}
\newtheorem{definition}[theorem]{Definition}
\newtheorem{remark}[theorem]{Remark}

\DeclareMathOperator{\hol}{hol}
\DeclareMathOperator{\nf}{nf}
\DeclareMathOperator{\id}{id}
\DeclareMathOperator{\PSL}{PSL}
\DeclareMathOperator{\interior}{int}

\newcommand{\III}{I\!I\!I}

\newcommand{\C}{{\mathbb{C}}}
\newcommand{\N}{{\mathbb{N}}}
\newcommand{\HH}{{\mathbb{H}}}
\newcommand{\R}{{\mathbb{R}}}

\newcommand{\cCC}{{\mathcal{CC}}}
\newcommand{\cF}{{\mathcal{F}}}
\newcommand{\cH}{{\mathcal{H}}}
\newcommand{\cK}{{\mathcal{K}}}
\newcommand{\cM}{{\mathcal{M}}}
\newcommand{\cL}{{\mathcal{L}}}
\newcommand{\cQ}{{\mathcal{Q}}}
\newcommand{\cR}{{\mathcal{R}}}
\newcommand{\cT}{{\mathcal{T}}}
\newcommand{\cV}{{\mathcal{V}}}
\newcommand{\cW}{{\mathcal{W}}}

\newcommand{\cML}{{\mathcal{ML}}}
\newcommand{\cCP}{{\mathcal{CP}}}

\newcommand{\restr}[1]{|_{#1}}

\newcommand{\gd}{\dot g}
\DeclareMathOperator{\WP}{WP}
\newcommand{\tr}{\mathrm{tr}}
\newcommand{\hess}{\mathrm{Hess}}
\newcommand{\nablab}{\overline{\nabla}}
\newcommand{\dvb}{\overline{\operatorname{div}}}
\DeclareMathOperator{\dv}{div}
\input{commands.tex}

\DeclareMathOperator{\CH}{CH}

\DeclareMathOperator{\dev}{dev}

\title[Induced metrics]{Convex co-compact hyperbolic manifolds are determined by the induced metric on the boundary of their convex core}

\author{Bruno Dular}
\address{Bruno Dular:
University of Luxembourg, FSTM, Department of Mathematics, 
Maison du nombre, 6 avenue de la Fonte,
L-4364 Esch-sur-Alzette, Luxembourg}
\email{bruno.dular@uni.lu}

\author{Jean-Marc Schlenker}
\address{Jean-Marc Schlenker:
University of Luxembourg, FSTM, Department of Mathematics, 
Maison du nombre, 6 avenue de la Fonte,
L-4364 Esch-sur-Alzette, Luxembourg}
\email{jean-marc.schlenker@uni.lu}
\thanks{BD was partially supported by FNR AFR grant 18890152. JMS was partially supported by FNR project O25/19559635/SIDE}

\begin{document}

\begin{abstract}
  We prove that a 3-dimensional convex co-compact hyperbolic manifold is uniquely determined by the induced metric on the boundary of its convex core. Moreover, infinitesimal rigidity holds off the Fuchsian locus: the map sending a convex co-compact structure to the induced metric on the boundary of the convex core is a $C^1$ diffeomorphism off the Fuchsian locus. This solves a conjecture of Thurston and provides an analog of the Ahlfors--Bers theorem, with the conformal metric at infinity replaced by the induced metric on the boundary of the convex core.
\end{abstract}

\maketitle

\setcounter{tocdepth}{1}
\tableofcontents 

\input{induced1.tex} 

\input{induced2.tex} 

\input{induced3.tex} 

\input{induced4.tex} 

\input{induced5.tex} 

\input{induced6.tex} 


\bibliographystyle{alpha}
\bibliography{bib}
\end{document}

%% file: commands.tex
\DeclareMathOperator{\Gr}{Gr}

\newcommand{\cE}{\mathcal{E}}

\newcommand{\sg}{\mathsf{g}}

\DeclareMathOperator{\loc}{loc}

\DeclareMathOperator{\proj}{proj}

%% file: induced1.tex
\section{Introduction and results}

\subsection{Main results}

In this paper we consider a 3-dimensional compact manifold with boundary $\bar M$ with interior $M$, and assume that $M$ admits a complete, convex co-compact hyperbolic metric. We denote by $\cCC$ the space of convex co-compact hyperbolic metrics on $M$, considered up to isotopy. Each convex co-compact hyperbolic metric $g\in \cCC$ equips $\partial M$ with a conformal structure, and the Ahlfors--Bers Theorem (see e.g. \cite[\S 5.3]{MR1638795} or \cite[\S\S 5.1, 5.2]{MR3586015}) asserts that $\cCC$ is parameterized by the Teichm\"uller space of the boundary, $\cT_{\partial M}$, in this manner.

Let $g\in \cCC$ be a convex co-compact metric. Then $(M,g)$ contains a smallest closed non-empty geodesically convex subset, its {\em convex core} $C(g)$. Thurston noticed that if $(M,g)$ is not Fuchsian, that is, $C(g)$ has non-empty interior, its boundary $\partial C(g)$ is homeomorphic to $\partial M$, and it is a disjoint union of locally convex pleated surfaces, so that its induced metric is hyperbolic~\cite[\S 8.5]{MR4554426}. (For Fuchsian metrics, we use the abstract boundary of the convex core as described in \Cref{sc:Fuchsian_structures}.) This construction determines a map $I:\cCC\to \cT_{\partial M}$, sending a convex co-compact hyperbolic metric on $M$ to the induced metric on the boundary of $C(g)$.

\begin{restatable}{theorem}{thmInduced} \label{tm:induced}
  The map $I:\cCC\to \cT_{\partial M}$ is a homeomorphism.
\end{restatable}

The map $I$ was already known to be continuous by work of Keen and Series~\cite{MR1331998} and surjective, e.g.\ by work of Labourie~\cite{MR1163450}. We also prove an infinitesimal rigidity result: any non-trivial infinitesimal deformation of a non-Fuchsian convex co-compact hyperbolic structure induces a non-zero infinitesimal variation of the induced metric on $\partial C(g)$. This has the following consequence for the restriction of $I$ to the space $\cCC^{\nf}$ of non-Fuchsian hyperbolic structures on $M$.

\begin{restatable}{theorem}{thmInf} \label{tm:C1}
  The map $I$ is a $C^1$ diffeomorphism off the Fuchsian locus.
\end{restatable}

The $C^1$-regularity is a result of Bonahon~\cite{MR1678469}. The new point of this theorem is that the differential of $I$ is everywhere injective (outside the Fuchsian locus).

\subsection{Bending laminations}

Previously, we proved that a non-Fuchsian convex co-compact hyperbolic structure on a given manifold is uniquely determined by the measured bending lamination on the boundary of its convex core \cite{uniqueness}, i.e.\ the bending map $\beta\colon\cCC^{\nf}\to\cML_{\partial M}$ is injective. Combined with earlier works of Bonahon--Otal and Lecuire~\cite{MR2144972,MR2207784,MR2464096,lecuire2025propernessbendingmap}, this implies that $\beta$ is a homeomorphism onto its image, which is an explicitly described open subset of $\cML_{\partial M}$.

This result was then extended to geometrically finite structures by the first-named author \cite{dular:geometrically}, and to one-sided degenerate structures~\cite{dular:one}.

In Section \ref{sc:bending}, we outline an alternate proof of this result in the convex co-compact case, slightly strengthened as it follows from infinitesimal rigidity of $\beta$. While $\cML_{\partial M}$ has no natural smooth structure, it has a natural piecewise linear structure. As such, Bonahon showed that $\beta$ is \emph{tangentiable}, a generalized form of differentiability~\cite{MR1678469}.

\begin{restatable}{theorem}{thmInfBend} \label{tm:infinitesimal_rigidity_bending}
    For every $g\in\cCC^{\nf}$, the tangent map $T_{g}\beta$ is a homeomorphism. Therefore, the bending map $\beta\colon\cCC^{\nf}\to\cML_{\partial M}$ is a bitangentiable homeomorphism onto its image.
\end{restatable}

This infinitesimal rigidity result is a direct consequence of Theorem \ref{tm:C1} and of a result of Bonahon \cite{MR1413855}, who proved the equivalence of the infinitesimal rigidity of convex co-compact hyperbolic metrics with respect to the induced metric and to the measured bending lamination on the boundary of the convex core.

Recently, the injectivity of the bending lamination map was proved \cite{uniqueness-ads} for GHMC anti-de Sitter (AdS) spacetimes, which are Lorentzian analogs of quasifuchsian hyperbolic manifolds, see \cite{mess}. However the arguments given here do not appear to apply to AdS spacetimes, and no direct analog of Theorem \ref{tm:infinitesimal_rigidity_bending} is known there.

\subsection{A word on the proofs}

We provide here a short outline of the proof of the main results.

\subsubsection{Normalization of deformations}

A key tool is an integration by parts that had previously eluded the authors. We state it in a Riemannian context, although it might well be possible to find an equivalent proof in terms of Lie-algebra valued deformation 1-forms, e.g.\ as in~\cite{MR1622600}. So we consider a Riemannian metric $g$ of constant curvature $-1$ on $\bar M$, smooth up to the boundary, such that $\partial M$ is convex, for instance a compact, geodesically convex domain with smooth boundary in a convex co-compact hyperbolic manifold. (Here and below, $\partial M$ is {\em convex} if its shape operator $B$, defined in Section \ref{ssc:surfaces} with respect to the exterior normal, satisfies $B\geq 0$.)


We denote by $\cM$ the space of hyperbolic metrics on $\bar M$, smooth up to the boundary, for which $\partial M$ is smooth and convex, without taking a quotient. For $g\in\cM$, we denote by $T_g\cM$ the space of first-order hyperbolic deformations of $g$, that is, of smooth symmetric bilinear forms $\dot g_0$ on $\bar M$ such that $g+t\dot g_0$ is hyperbolic at first order in $t$.
However we will usually consider elements of $T_g\cM$ as vector-valued 1-forms on $M$, through the natural identification using $g$ between bilinear forms on $M$ and vector-valued 1-forms on $M$.

Consider then a first-order deformation $\dot g_0$ of $g$. From a geometric point of view, $\dot g_0$ is well-defined up to the addition of the first-order variation of $g$ induced by a vector field $v$, that is, up to $\cL_vg$. This indeterminacy is fixed using \cite[Lemma 1 \& 2]{ecb}.

\begin{restatable}{lemma}{lemNormal} \label{lm:normalization}
  Let $g\in \cM$, and let $\dot g_0\in T_g\cM$. There exists a unique vector field $v$ on $\bar M$, orthogonal to $\partial M$, such that $\dot g=\dot g_0+\cL_vg$ is traceless and divergence-free.
\end{restatable}

Let $n$ be the exterior unit normal to $\partial M$, then the restriction of $v$ to $\partial M$ can be written as $v=fn$ for some smooth function $f\colon\partial M\to\R$. We will denote by $(\dot g, f)$ the pair obtained by this normalization of a first-order deformation $\dot g_0$, and call $(\dot g,f)$ a {\em normalized deformation}.

We also consider the first-order variation $\dot g$ of the metric $g$ as a vector-valued 1-form on $M$. On the boundary, we denote by $\dot g_\top$ the restriction of $\dot g$ to $T\partial M$, and we use the same notation for other $1$-forms. For a vector field $X$ along $\partial M$, we denote by $X^\top$ its component tangent to $\partial M$, and by $X^\perp=\langle X,n\rangle$ the coordinate of its normal component, so that $X=X^\top+X^\perp n$. So $\dot g_\top^\top$ is the orthogonal projection to $T\partial M$ of $\dot g_\top$, and $\dot g(n)^\perp=\dot g(n,n)$.

Let $I$ be the induced metric on $\partial M$, following the classical notation as the first fundamental form on the boundary. Its first-order variation under $\dot g_0$ is $\dot{I}=(\dot g_0)_{\top}^{\top}$. With respect to the normalized deformation $(\dot g,f)$ and considered also as a vector-valued 1-form on $\partial M$, it can be expressed as
$$\dot I = \dot g_\top^\top -2fB~,$$
where $B$ denotes the shape operator of the boundary.

\subsubsection{An integration by parts}

We will use a simple integration by parts, which had escaped the attention of the authors until now.
 
\begin{restatable}{lemma}{lemIntegral} \label{lm:integral}
  Let $g\in \cM$, and let $(\dot g,f)$ be a normalized deformation of $g$.
  Let $\beta$ be a symmetric $TM$-valued $1$-form on $M$, smooth up to $\partial M$, and
  $\psi$ a smooth function on $\partial M$. If $\beta_\top^\top=2\psi B$ on $\partial M$, then
  \begin{equation} \label{eq:integral}
    \int_M\left(\langle d^\nabla\gd, d^\nabla\beta\rangle+\langle \gd, \beta\rangle\right)~dv
    +\int_{\partial M}\left(4Hf\psi+\langle Pw, w_{\beta,\psi}\rangle\right)~da=0~.
  \end{equation}
\end{restatable}

Equation \eqref{eq:integral} is proved in Section \ref{sc:rigidity}, where the notation is explained. We then use it in the same section to give a direct proof of the infinitesimal rigidity of hyperbolic manifolds with smooth, convex boundary with respect to the induced metric on the boundary --- any non-trivial first-order variation of the interior metric induces a non-trivial variation of the boundary metric. Although this was already proved (when the boundary is strongly convex) in \cite{MR2208419}, the proof provided here is simpler and entirely different.

\subsubsection{Approximation of $\partial C(g)$ by $k$-surfaces}

We will use the fact, proved by Labourie \cite{MR1125669}, that, in a convex co-compact hyperbolic manifold $M$, the complement $M\smallsetminus C(g)$ of the convex core of $M$ admits a unique foliation by closed surfaces $S_k$ of constant curvature $k$, $k\in (-1,0)$, which are homeomorphic to $\partial M$. Therefore, for each convex co-compact metric $g\in \cCC$, $M$ contains a unique compact, convex domain $N_k$ with boundary $\partial N_k=S_k$ of constant curvature $k$.

Moreover, it follows from the results of \cite{MR1163450,MR2208419} that the map $I_k$ sending a convex co-compact metric $g\in \cCC$ to the (rescaled) induced metric on $S_k$, denoted by $I_k(g)$, is a diffeomorphism from $\cCC$ to $\cT_{\partial M}$. We will denote by $J_k:\cT_{\partial M}\to \cCC$ the inverse diffeomorphism.

\subsubsection{The dual volume}

For $g\in\cCC$, the {\em dual volume} of the convex core is defined (see e.g. \cite{MR2569616}) as
$$ V^*(g)=V(C(g))-\frac12L_{\beta(g)}(I(g))~, $$
where $L_{\beta(g)}(I(g))$ is the length of $\beta(g)$ for the hyperbolic metric $I(g)$.

When $N\subset M$ is a compact, geodesically convex subset with smooth boundary, its dual volume (see e.g. \cite[\S 7]{cyclic2} or \cite{mazzoli2018}) is defined as
$$ V^*(N) = V(N) - \frac 12\int_{\partial N} H~ da~, $$
where (as everywhere below) $H=\tr(B)$ denotes the mean curvature of the boundary, defined as the trace of the shape operator. This applies in particular to the subsets $N_k$, $k\in (-1,0)$.

Since the domains $N_k$, $k\in (-1,0)$, are uniquely determined by the induced metric on their boundary, their dual volumes determine functions
$$ \cV_k^*: \cT_{\partial M}\to \R~. $$

\subsubsection{Estimates on the dual volume}

The main tool in the proof of Theorem \ref{tm:induced} is a lower bound on the Hessian of the dual volume $\cV^*_k$: it is bounded from below by (a constant times) the pull-back to $\cT_{\partial M}$ of a fixed metric $g_{\cCC}$ on $\cCC\setminus \cF$, minus a correction term which is (a constant times) the Weil--Petersson metric $g_{\WP}$ on $\cT_{\partial M}$. The constants depend on a compact subset of $\cCC\setminus \cF$, but not on $k$. Here and elsewhere, $\cF$ denotes the set of Fuchsian hyperbolic metrics on $M$, considered up to isotopy, and is therefore a subset of $\cCC$.

\begin{restatable}{lemma}{lemHessian} \label{lm:hessian}
  Let $\cK \subset\cCC\smallsetminus\cF$ be compact. There are constants $a_1,a_2,a_3>0$ such that, for every $k\in(-1,-\frac12]$, $h\in I_k(\cK)$ and $q\in T_h\cT_{\partial M}$,
  \[
  |(d\cV^*_k)_h(q)|\le a_3|q|_{\WP},\qquad
  \hess_{\WP}(\cV^*_k)(h)(q,q)\geq a_1 \|(dJ_k)_h(q)\|^2_{\cCC}-a_2 |q|^2_{\WP}.
  \]
\end{restatable}

This differential lemma can be integrated over short Weil--Petersson geodesics to obtain the following local form.

\begin{restatable}{lemma}{lemIntegrated} \label{lm:integrated}
  Let $\cK\subset\cCC\smallsetminus\cF$ be compact, and $r>0$ such that
  $$ \cK_{2r}=\{g\in\cCC\smallsetminus\cF~:~d_{\cCC}(g,\cK)\leq 2r\} $$
  is compact. Let $a_1,a_2$ be given by Lemma \ref{lm:hessian} for $\cK_{2r}$. There exists $\delta>0$ such that, for all $k\in(-1,-\frac 12]$, $g_0\in\cK$ and $g_1\in\cCC$ with $d_{\WP}(I_k(g_0),I_k(g_1))<\delta$, if $\gamma:[0,1]\to\cT_{\partial M}$ is the constant-velocity Weil--Petersson geodesic from $I_k(g_0)$ to $I_k(g_1)$, then
  \begin{enumerate}
    \item $d_{\cCC}(J_k(\gamma(t)),\cK)<2r$ for all $t\in[0,1]$,
    \item we have
    \begin{equation*}
      \begin{aligned}
        a_1 d_{\cCC}(g_0,g_1)^2&\leq (d\cV^*_k)_{I_k(g_1)}(\dot\gamma(1))-(d\cV^*_k)_{I_k(g_0)}(\dot\gamma(0))\\
        &\qquad+a_2\,d_{\WP}(I_k(g_0),I_k(g_1))^2 .
      \end{aligned}
    \end{equation*}
  \end{enumerate}
\end{restatable}

The first conclusion of \Cref{lm:integrated} gives injectivity of $I$ whenever the fibre meets $\cCC^{\nf}$. Indeed, if $g_0\in\cCC^{\nf}$ and $g_1\in\cCC$ satisfy $I(g_0)=I(g_1)$, then \Cref{lm:integrated}(1), applied with $\cK=\{g_0\}$ and taking $r\to 0$, forces $g_1=g_0$. Every remaining nonempty fibre lies in the Fuchsian locus and is finite by \Cref{prop:injectivity_Fuchsian}. Compact convergence of the homeomorphisms $I_k$ to $I$ then makes each such fibre a singleton.

\subsubsection{Infinitesimal rigidity}

For $g\in\cCC$, set
\[
    \vartheta(g) = -\frac 12(dL_{\beta(g)})_{I(g)}
    \in T^*_{I(g)}\cT_{\partial M}~,
\]
where the differential is taken in the metric variable,
with the bending lamination held fixed.

For proving infinitesimal rigidity, we use the second conclusion of \Cref{lm:integrated}, passing the estimate to the limit as $k\to -1$. Combined with results on the regularity of the map sending $g\in \cCC$ to $\vartheta(g)$, which follows from \cite{MR2569616}, and the convergence of $(I_k(g), d_{I_k(g)}\cV_k^*)$ to $\vartheta(g)$ as $k\to -1$, due to Mazzoli, we obtain an analogous estimate at $k=-1$ in \Cref{lm:limit} below.


\begin{restatable}{lemma}{lemLimit}\label{lm:limit}
  Let $g_0\in\cCC\smallsetminus\cF$. There exist an open
  neighborhood $U$ of $g_0$ in $\cCC\smallsetminus\cF$
  and constants $a_1,a_2>0$ such that, for all $g_1,g_2\in U$,
  the constant-velocity Weil--Petersson geodesic
  $\gamma:[0,1]\to\cT_{\partial M}$ from $I(g_1)$ to $I(g_2)$
  satisfies
  \begin{equation}\label{eq:limit}
    a_1d_{\cCC}(g_1,g_2)^2 \leq \vartheta(g_2)(\dot\gamma(1)) - \vartheta(g_1)(\dot\gamma(0)) +a_2d_{WP}(I(g_1),I(g_2))^2.
  \end{equation}
\end{restatable}

To prove \Cref{tm:C1}, i.e. that $dI$ is injective at non-Fuchsian metrics, we use \eqref{eq:limit}, together with the fact that $\vartheta$ is $C^1$, which is a direct consequence of the main result of \cite{MR2569616}, see \Cref{lem:covector_C1}. Let $D$ be the Levi-Civita connection of the Weil--Petersson metric on $\cT_{\partial M}$, seen as a connection on $T^*\cT_{\partial M}$. (The choice of the connection here is in fact irrelevant.) Let $g\in\cCC\smallsetminus\cF$, let $\xi\in T_g\cCC$, and let $(g_t)_{t\in [0,t_0]}$ be a smooth curve with $g_0=g$ and velocity $\xi$ at $t=0$. For $g_1=g$ and $g_2=g_t$ with $t$ small enough, the first term in the right-hand side of \eqref{eq:limit} is
$$ \vartheta(g_t)(\dot\gamma(1))-\vartheta(g)(\dot\gamma(0))=t^2(D_\xi\vartheta)(dI(\xi))+o(t^2)~, $$
where $D_\xi\vartheta\in T^*_{I(g)}\cT_{\partial M}$ is the covariant derivative of $\vartheta$ along $\xi$. Therefore \eqref{eq:limit} has the following second-order development:
\begin{equation}\label{eq:second}
  a_1\|\xi\|_{\cCC}^2\leq(D_\xi\vartheta)(dI(\xi))+a_2|dI(\xi)|_{\WP}^2~.
\end{equation}
It follows that $dI$ is injective. This is described in detail, with a slightly different argument, in \Cref{sc:infinitesimal}.


\subsection*{Acknowledgements}

The second-named author would like to thank Francis Bonahon, Francesco Bonsante, Qiyu Chen, Fran\c{c}ois Labourie, Roman Prosanov and Graham Smith for many discussions, over the last decades, which ultimately were useful for this project.

\subsection*{Note on the use of AI}

This paper is the outcome of continued efforts which, over a long time, led to partial results, such as those of \cite{ecb,MR2208419}, and also to the study and development of several notions that play a key role in the proof, such as the dual volume. However AI tools played a key role in the proof by providing the statement and proof of the integration by parts in Lemma \ref{lm:integral}. In spite of significant efforts, this integration by parts formula had previously eluded the authors. AI tools were also used at various stages in writing the paper, however the manuscript has been mostly written, and entirely and carefully checked, by its human authors.


%% file: induced2.tex
\section{Background and notation}
\label{sc:background}

\subsection{Notation}

We sum up here, for the reader's convenience, notations used throughout the paper. Here $k\in (-1,0)$.
\begin{itemize}
\item $M$ the interior of a compact manifold with boundary $\bar M$, which admits a complete, convex co-compact hyperbolic metric,
\item with a small abuse of notation, $\partial M=\partial \bar M$,
\item $\cM$ the space of hyperbolic metrics on $\bar M$, smooth up to the boundary, with convex boundary (without quotient),
\item $\cCC$ the space of convex co-compact hyperbolic metrics on $M$, considered up to isotopy,
\item $\cF\subset \cCC$ the subset of Fuchsian convex co-compact structures on $M$, that is, those for which the convex core is 2-dimensional, and $\cCC^{\nf}\coloneqq\cCC\smallsetminus\cF$ its complement,
\item $\cT_{\partial M}$ the Teichm\"uller space of $\partial M$,
\item $\cML_{\partial M}$ the space of measured laminations on $\partial M$,
\item $\cCP_{\partial M}$ the space of complex projective structures on $\partial M$,
\item for all $g\in \cCC$, $S_k$, the unique (possibly disconnected) closed surface in $M\setminus C(M)$ of constant curvature $k$ and bounding a compact domain $N_k\subset M$,
\item $I_k\colon\cCC\to \cT_{\partial M}$ the map sending a convex co-compact metric on $M$ to the induced metric on $S_k$, rescaled by a factor $|k|$ to have constant curvature $-1$,
\item $\III_k\colon\cCC\to \cT_{\partial M}$ the map sending a convex co-compact metric on $M$ to the third fundamental form of $S_k$, rescaled by a factor $|k/(k+1)|$ to have constant curvature $-1$,  
\item $J_k\colon\cT_{\partial M}\to \cCC$ the inverse map,
\item $V^*_k\colon\cCC\to \R$ the function sending $g\in \cCC$ to the dual volume of $N_k$,
\item $V^*\colon\cCC\to \R$ the function sending $g\in \cCC$ to the dual volume of $C(M)$,
\item $\cV^*_k=V^*_k\circ J_k\colon\cT_{\partial M}\to \R$,
\item $I\colon\cCC\to\cT_{\partial M}$ and $\beta\colon\cCC\to\cML_{\partial M}$ the maps sending $g$ to the induced metric and to the bending lamination of $\partial C(g)$ (see \Cref{sc:Fuchsian_structures} for Fuchsian $g$),
\item $L_\mu\colon\cT_{\partial M}\to\R$ the length function of $\mu\in\cML_{\partial M}$,
\item $\vartheta\colon\cCC\to T^*\cT_{\partial M}$ the map sending $g$ to $-\frac12(dL_{\beta(g)})_{I(g)}$.
\end{itemize}

\subsection{Surfaces in $\HH^3$}
\label{ssc:surfaces}

We use the following classical facts. Here we consider a smooth, oriented surface $S$ in $\HH^3$, or in a hyperbolic manifold, and we denote by $n$ its oriented unit normal vector field. The {\em shape operator} $B:TS\to TS$ is defined, for any tangent vector field $X$ on $S$, as
$$ BX = \nabla_Xn~, $$
where $\nabla$ denotes the Levi-Civita connection of the ambient hyperbolic metric. The Gauss equation then states that $K=-1+\det B$, where $K$ is the curvature of the induced metric on $S$. Moreover, the Codazzi equation states that for any two vector fields $X,Y$ tangent to $S$, $(\nablab_XB)Y=(\nablab_YB)X$, where $\nablab$ denotes the Levi-Civita connection of the induced metric on $S$.

It then follows that, denoting by $\dvb$ the divergence operator on $S$,
\begin{equation}\label{eq:codazzi}
  \dvb B=\nablab H~
\end{equation}
because, for any vector field $Y$ tangent to $S$, if $(e_1, e_2)$ denotes a local orthonormal frame on $S$,
$$ \langle\dvb (B),Y\rangle=\sum_i\langle e_i,(\nablab_{e_i}B)Y\rangle=\sum_i\langle e_i,(\nablab_YB)e_i\rangle=dH(Y)~. $$

When $S$ is the boundary of a domain and $n$ is the exterior normal, $S$ is {\em convex} if $B\geq 0$, and {\em strongly convex} if $B$ is positive definite.

We use the notation
$$ P =H\id-B~, $$
so that $\dvb P=0$.

It also follows from \eqref{eq:codazzi} that, for a vector field $X$ tangent to $S$ and a function $u$ on $S$,
\begin{equation}\label{eq:divP}
  \dvb(PX)=\tr(P\nablab X)~,\qquad \dvb(P\nablab u)=\tr(P\hess u)~.
\end{equation}
By the Cayley--Hamilton theorem,
\begin{equation}\label{eq:CH}
  B^2=HB-(\det B)\id~,\qquad PB=BP=(\det B)\id~,
\end{equation}
so $P$ is the adjugate of $B$, and $\frac{d}{dt}\det(B+tC)|_{t=0}=\tr(PC)$ for every endomorphism $C$ of $TS$. If $B\geq 0$, then $H\geq 0$ and $P\geq 0$, since $P$ has the same eigenvalues as $B$, exchanged.

\subsection{Normal deformations of surfaces in $\HH^3$}

We will also use a well-known formula for the first-order variation of the shape operator of a surface under a normal deformation, see e.g. \cite[\S 3]{huisken-polden}.

\begin{lemma} \label{lm:normal}
  Under a first-order normal deformation $fn$ of a surface $S\subset \HH^3$,
  \begin{equation}\label{eq:BLv}
  \dot B = -\hess(f) +f(\id - B^2)~.
  \end{equation}
\end{lemma}

\subsection{Deformations of hyperbolic metrics on surfaces}
\label{ssc:deformations_hyperbolic_metrics}

Let $S$ be a closed surface, equipped with a Riemannian metric $h$. Let $\dot h$ be a first-order deformation of $h$. We consider $\dot h$ up to {\em trivial} deformations, that is, up to the addition of a term of the form $\cL_vh$, where $v$ is a vector field on $S$ and $\cL$ denotes the Lie derivative. A standard result (see e.g. \cite[Theorem 2.4.1]{MR1164870} or \cite[Lemma 2.5]{MR3181674}) is that if $(S,h)$ is hyperbolic, then any first-order deformation $\dot h$ can be uniquely normalized, by adding a trivial deformation, under a form that satisfies the Bianchi gauge, that is, such that $2\dv \dot h-d\tr(\dot h)=0$. Alternatively they can be normalized to be divergence-free. 

Moreover, the first variation of the curvature of $h$ in the direction of a symmetric $2$-tensor $h(\eta\cdot,\cdot)$, with $\eta$ self-adjoint for $h$, is \cite[1.174(e)]{Be}
\begin{equation}\label{eq:Kprime}
  2K'(h(\eta\cdot,\cdot))=\dv\dv\eta-\Delta\tr(\eta)-K\tr(\eta)~.
\end{equation}
In particular $K'(h(\sigma\cdot,\cdot))=0$ if $\sigma$ is traceless and divergence-free. Conversely, if $K(h)=-1$ and $K'(\dot h)=0$ --- the deformation is among hyperbolic metrics --- then, if $\dot h$ satisfies the Bianchi gauge, it is divergence-free and trace-free. As a consequence, any first-order deformation of a hyperbolic metric among hyperbolic metrics (i.e. such that the curvature remains $-1$ at first order) can be normalized, by adding the Lie derivative of a vector field, to be divergence-free and trace-free.


\subsection{Conformal parameterization}\label{sc:conformal_boundary}

For $g\in\cCC$, we write $(M,g)=\HH^3/\Gamma_g$, where $\Gamma_g\subset\PSL_2(\C)$ is the image of a holonomy representation of $g$. Denote by $\Omega_g$ the domain of discontinuity of $\Gamma_g$, and by $\Lambda_g$ its limit set. The quotient $\Omega_g/\Gamma_g$ is the boundary at infinity of $(M,g)$, which naturally carries a complex projective structure. The marking of $M$ induces a marking of its boundary at infinity by $\partial M$. We denote by $Z(g)\in \cCP_{\partial M}$ the resulting complex projective structure on $\partial M$, and by $c(g)\in\cT_{\partial M}$ its underlying conformal structure.

We use the Ahlfors--Bers theorem in the following form, where the marking is considered up to isotopy (see \cite[\S~5.3]{MR1638795}).

\begin{theorem}[Ahlfors--Bers]\label{tm:ahlfors_bers}
  The map $c\colon\cCC\to\cT_{\partial M}$ sending $g$ to its conformal structure at infinity $c(g)$ is a homeomorphism.
\end{theorem}

We equip $\cCC$ with the smooth structure induced by this parameterization.

\subsection{Holonomy and nearby metrics}
\label{ssc:holonomy}

For $g\in\cCC$, with the notation of the previous section, the convex core $C(g)$ is the quotient by $\Gamma_g$ of the convex hull $\CH(\Lambda_g)$. The holonomy map, from $\cCC$ to the character variety of $\pi_1M$ in $\PSL_2(\C)$, is a local diffeomorphism onto an open subset of the smooth part of the character variety \cite[\S 10]{marden}, \cite[Ch.~8]{kapovich}. Moreover, the projection from representations to characters has smooth local sections near non-elementary representations.

Let $g_*\in\cCC$. We identify the universal cover of $M$ with $\HH^3$ using $g_*$, so that $\pi_1M$ is identified with $\Gamma_{g_*}$.
Let $K_*$ be a compact domain of $(M,g_*)$ with smooth, strongly convex boundary, which contains $C(g_*)$, for instance $K_*=N_k(g_*)$ for some $k\in(-1,0)$. The nearest point retraction is a deformation retraction of $M$ onto $K_*$, so the inclusion of $K_*$ in $M$ is a homotopy equivalence. By the Ehresmann--Thurston principle \cite[I.1.7]{MR0903850}, whose construction depends smoothly on the holonomy, there are a neighbourhood $U$ of $g_*$ in $\cCC$ and an open subset $\cW\subset M$ with compact closure, which contains $K_*$ and retracts onto it, with the following properties. For $g\in U$, there are a hyperbolic metric $m_g$ on $\cW$, a developing map $\dev_g:\tilde\cW\to\HH^3$ of its lift to the preimage $\tilde\cW$ of $\cW$ in $\HH^3$, and a representation $\rho_g:\Gamma_{g_*}\to\PSL_2(\C)$ conjugate to the holonomy of $g$, which depend smoothly on all variables, such that $m_{g_*}=g_*$ on $\cW$, $\dev_{g_*}$ is the inclusion, $\rho_{g_*}$ is the identity, and
\begin{equation}\label{eq:ET}
  \dev_g\circ\gamma=\rho_g(\gamma)\circ\dev_g~,\qquad \gamma\in\Gamma_{g_*}~.
\end{equation}

For $g\in U$, we take $\Gamma_g=\rho_g(\Gamma_{g_*})$, so that $\Lambda_g$ is the limit set of $\rho_g(\Gamma_{g_*})$. By \eqref{eq:ET}, $\dev_g$ induces a local isometry $\phi_g$ from $(\cW,m_g)$ to $(M,g)$, which is compatible with the markings: it is homotopic to the inclusion of $\cW$ in $M$. After reducing $U$, the boundary of $K_*$ is strongly convex for $m_g$, so $\dev_g$ is injective on the preimage of $K_*$, with convex image \cite[\S 2]{MR2208419}. It then follows from \eqref{eq:ET} that $\phi_g$ is an embedding on $K_*$, and that $\phi_g(K_*)$ is a convex domain of $(M,g)$, which therefore contains $C(g)$. We use $\phi_g$ to identify $C(g)$, and the other subsets of $\phi_g(K_*)$, with subsets of $K_*$. With this identification, a point of $K_*$ is in $C(g)$ if and only if $\dev_g$ maps its lifts to $\CH(\Lambda_g)$.

\subsection{Fuchsian structures}\label{sc:Fuchsian_structures}

In this paper, $g\in\cCC$ is called \emph{Fuchsian} if its convex core $C(g)$ is 2-dimensional. Equivalently, $\CH(\Lambda_g)$ is contained in a totally geodesic plane in $\HH^3$. In this case, $C(g)$ is a compact hyperbolic surface with possibly empty geodesic boundary, and possibly one-sided. We denote by $\partial C(g)$ its \emph{abstract boundary}, obtained from the unit normal double cover of $C(g)$ by identifying the two points over each point of its intrinsic boundary~\cite{MR1678469}. When $C(g)$ is two-sided, $\partial C(g)$ is the double of $C(g)$ along its intrinsic boundary. The metric of $C(g)$ induces a hyperbolic metric on $\partial C(g)$ since the gluing occurs along geodesics, and the nearest-point retraction from the boundary at infinity induces a marking by $\partial M$. This yields a marked hyperbolic metric on $\partial M$, denoted $I(g)\in\cT_{\partial M}$, as in the non-Fuchsian case.

We denote by $p:\partial C(g)\to C(g)$ the natural projection, and by $\partial_iC(g)$ the intrinsic boundary of $C(g)$. The abstract boundary is folded along the multicurve $p^{-1}(\partial_iC(g))$. We call the corresponding multicurve on $\partial M$, with weight $\pi$ on each component, the bending lamination $\beta(g)\in\cML_{\partial M}$ of $\partial C(g)$. So $\beta(g)=0$ if $\partial_iC(g)=\emptyset$. With this convention, as in the non-Fuchsian case, $Z(g)$ is obtained by grafting $I(g)$ along $\beta(g)$, see \cite{MR0903852,MR2497780}.


%% file: induced3.tex
\section{Rigidity of convex domains with smooth boundary}
\label{sc:rigidity}

The goal of this section is to prove Lemma \ref{lm:integral}, and then give a first application by providing a direct proof of the infinitesimal rigidity of hyperbolic domains with convex boundary. The first step is to recall a convenient normalization of first-order deformations.

In this section, $g$ is a hyperbolic metric on $\bar M$, smooth up to the boundary, such that $\partial M$ is convex: $B\geq 0$ for the exterior unit normal $n$. We consider a first-order hyperbolic deformation of $g$, that is, a smooth symmetric $2$-tensor $\gd_0$ on $\bar M$ such that $g+t\gd_0$ remains hyperbolic at first order for $t>0$. However as mentioned above we consider $\gd_0$ as a vector-valued 1-form on $M$. The corresponding variation of the induced metric on the boundary is $\dot I=(\gd_0)_\top^\top$, also considered as a vector-valued 1-form on $\partial M$.

\subsection{Normalization of deformations of metrics}

We recall here a normalization lemma, taken from \cite{ecb} and already mentioned in the introduction.

\lemNormal*


Since $\gd$ is a traceless, divergence-free first-order hyperbolic deformation, it satisfies the linearized Einstein equation $\nabla^*\nabla\gd=2\gd$, see \cite[Ch.~12]{Be}, and the Weitzenb\"ock formula (see \cite[(30)]{ecb}):
$$ \left(d^\nabla\right)^*d^\nabla\gd=\nabla^*\nabla\gd-3\gd~. $$
Therefore
\begin{equation}\label{eq:W}
  \left(d^\nabla\right)^*d^\nabla\gd+\gd=0\quad\text{on }M~.
\end{equation}

\subsection{Boundary identities}

The proof of Lemma \ref{lm:integral} relies on an integration by parts on $M$, see Section \ref{ssc:parts}. This integration by parts yields boundary terms that need to be transformed to obtain a suitable form. This section contains elementary computations on boundary terms that make this transformation possible below.

Let $\gd$ be a symmetric, traceless and divergence-free $TM$-valued $1$-form on $\bar M$. On $\partial M$, let $u=\gd(n)^\top$, a vector field tangent to $\partial M$, so that $\gd(n)=u+\gd(n)^\perp n$.

\begin{lemma}\label{lm:identities}
Let $x$ be a vector field on $\partial M$. Then
\begin{eqnarray}
  ((d^\nabla\gd)(n,\cdot))_\top^\top&=&(\nabla_n\gd)_\top^\top-\nablab u-\gd(n)^\perp B+\gd_\top^\top B~,\label{eq:dT}\\
  ((d^\nabla\gd)(n,x))^\perp&=&\langle(\nabla_n\gd)(n)^\top-\nablab(\gd(n)^\perp)+2Bu,x\rangle~,\label{eq:dn}\\
  0&=&(\nabla_n\gd)(n)^\top+\dvb(\gd_\top^\top)+(H\id+B)u~,\label{eq:divT}\\
  0&=&(\nabla_n\gd)(n)^\perp+\dvb(u) + H\gd(n)^\perp-\tr(B\gd_\top^\top)~,\label{eq:divn}\\
  0&=&\tr(\nabla_n\gd)_\top^\top+(\nabla_n\gd)(n)^\perp~.\label{eq:trace}
\end{eqnarray}
Moreover, the first-order variation of $B$ determined by $\gd$ is
\begin{equation}\label{eq:Bprime}
  B'(\gd)=\frac12\bigl((\nabla_n\gd)_\top^\top-\nablab u-(\nablab u)^*-\gd(n)^\perp B+B\gd_\top^\top-\gd_\top^\top B\bigr)~,
\end{equation}
and
\begin{equation}\label{eq:trBprime}
  \tr (B'(\gd))=-\frac12\bigl(\dvb(u)+\tr(B\gd_\top^\top)\bigr)~.
\end{equation}
\end{lemma}

\begin{proof}
  Since $\nabla_xn=Bx$, we have
  \begin{eqnarray*}
    (\nabla_x\gd)(n) & = & \nabla_x(\gd(n))-\gd(Bx) \\
    & = &\nabla_x(u+\gd(n)^\perp n)-\gd(Bx)~.
  \end{eqnarray*}
  However,
  $$ \nabla_xu=\nablab_xu-\langle Bx,u\rangle n~, $$
  while
  $$ \nabla_x(\gd(n)^\perp n)=d(\gd(n)^\perp)(x)n+\gd(n)^\perp Bx $$
  and
  $$ \gd(Bx)=\gd_\top^\top(Bx)+\langle Bx,u\rangle n~. $$
  So
\begin{equation}\label{eq:dxn}
  (\nabla_x\gd)(n)=\nablab_xu+\gd(n)^\perp Bx-\gd_\top^\top(Bx)+\bigl(d(\gd(n)^\perp)(x)-2\langle Bx,u\rangle\bigr)n~.
\end{equation}
Since $(d^\nabla\gd)(n,x)=(\nabla_n\gd)(x)-(\nabla_x\gd)(n)$ and $((\nabla_n\gd)(x))^\perp=\langle x,(\nabla_n\gd)(n)^\top\rangle$, this gives \eqref{eq:dT} and \eqref{eq:dn}.

Let $(e_1,e_2)$ be an orthonormal frame of $T\partial M$ with $\nablab e_i=0$ at a point $p$, so that $\sum_i\nabla_{e_i}e_i=-Hn$ at $p$. Then, at $p$,
$$ \dv\gd=(\nabla_n\gd)(n)+\sum_i\nabla_{e_i}(\gd(e_i))+H\gd(n)~. $$
Moreover, since $\gd(e_i)=\gd_\top^\top(e_i)+\langle e_i,u\rangle n$,
$$ \sum_i\nabla_{e_i}(\gd(e_i))=\dvb(\gd_\top^\top)+Bu+\left(\dvb(u)-\tr(B\gd_\top^\top)\right)n~. $$
The tangent and normal components of $\dv\gd=0$ are \eqref{eq:divT} and \eqref{eq:divn}, and $\tr(\nabla_n\gd)=d(\tr(\gd))(n)=0$ is \eqref{eq:trace}, because $\tr(\gd)=\tr(\gd_\top^\top)+\gd(n)^\perp$.

Let $n_t$ be the exterior unit normal of $\partial M$ for $g_t=g+t\gd$, and $\nabla^t=\nabla+t\dot\Gamma+O(t^2)$ its Levi-Civita connection, where \cite[1.174]{Be}
$$ 2\langle\dot\Gamma(x,y),z\rangle=\langle(\nabla_x\gd)(y)+(\nabla_y\gd)(x),z\rangle-\langle(\nabla_z\gd)(x),y\rangle~. $$
The shape operator $B_tx=\nabla^t_xn_t$ is tangent to $\partial M$, since $g_t(\nabla^t_xn_t,n_t)=0$. Differentiating $g_t(n_t,z)=0$ and $g_t(n_t,n_t)=1$ gives
$$ \dot n=-u-\frac12\gd(n)^\perp n~, $$
and differentiating $B_tx$ gives
$$ B'(\gd)x=\nabla_x\dot n+\dot\Gamma(x,n)~. $$
For $x,z$ tangent to $\partial M$,
$$ \langle\nabla_x\dot n,z\rangle=-\langle\nablab_xu+\frac12\gd(n)^\perp Bx,z\rangle~, $$
and, by \eqref{eq:dxn} and the symmetry of $\nabla_z\gd$,
$$ 2\langle\dot\Gamma(x,n),z\rangle=\langle(\nabla_n\gd)_\top^\top x+\nablab_xu-(\nablab u)^*x-\gd_\top^\top Bx+B\gd_\top^\top x,z\rangle~. $$
This gives \eqref{eq:Bprime}. Its trace is $\frac12\bigl(\tr(\nabla_n\gd)_\top^\top-2\dvb u-H\gd(n)^\perp\bigr)$, and \eqref{eq:trBprime} follows from \eqref{eq:trace} and \eqref{eq:divn}.
\end{proof}

Let now $\gd_0$ be a first-order hyperbolic deformation of $g$, whose variation of the induced metric is $\dot I=\sigma$, with $\sigma$ traceless and divergence-free, and let $(\gd,f)$ be its normalized deformation. We now consider the boundary terms associated to $f$ in addition to those associated to $\gd$. We put
$$ w=u-2\nablab f~. $$

\begin{lemma}\label{lm:flux}
On $\partial M$,
\begin{gather}
  \gd_\top^\top=\sigma+2fB~,\qquad \gd(n)^\perp=-2fH~,\label{eq:bv}\\
  \tr(PB'(\gd))=-\dvb(P\nablab f)-KHf~,\label{eq:gauss-lin}\\
  ((d^\nabla\gd)(n,x))^\perp=-\langle Pw,x\rangle~,\label{eq:flux1} \\
  \tr\bigl(B((d^\nabla\gd)(n,\cdot))_\top^\top\bigr)=-2Hf-\dvb(Pw)~.\label{eq:flux2}
\end{gather}
\end{lemma}

\begin{proof}
  Recall that $v$ is the normalization vector field on $M$, with $v=fn$ on the boundary. For $x,y$ tangent, $\nabla_xv=df(x)n+fBx$, so $(\cL_vg)(x,y)=2f\langle Bx,y\rangle$, and $\gd_\top^\top=\sigma+2fB$. Moreover $\gd(n)^\perp=-\tr(\gd_\top^\top)=-2fH$, because $\tr(\gd)=0$.

  For every hyperbolic metric $g'$ on $\bar M$, the Gauss equation of $\partial M$ states that
  $$ K(I')=-1+\det B(g')~, $$
  where $I'$ is the induced metric. We differentiate it along the hyperbolic variation $g+t\gd_0$. The left-hand side has derivative $K'(\dot I)=0$, by \eqref{eq:Kprime} because $\sigma$ is assumed to be traceless and divergence-free. So $\tr(PB'(\gd_0))=0$.

  Equation \eqref{eq:BLv} indicates that
  $$ B'(\gd_0)=B'(\gd)+\hess f-f(\id-B^2)~, $$
  and $\tr(P\hess f)=\dvb(P\nablab f)$ by \eqref{eq:divP}, while
  $$ \tr(P(\id-B^2))=H-(\det B)H=-KH $$
  by \eqref{eq:CH}. This gives \eqref{eq:gauss-lin}.

  Equations \eqref{eq:dn} and \eqref{eq:divT} show that
  $$ ((d^\nabla\gd)(n,x))^\perp=-\langle\dvb(\gd_\top^\top)+\nablab(\gd(n)^\perp)+Pu,x\rangle~. $$
  By \eqref{eq:bv}, $\dvb(\sigma)=0$ and \eqref{eq:codazzi},
  $$ \dvb\gd_\top^\top=2(B\nablab f+f\nablab H) $$
  and
  $$ \nablab(\gd(n)^\perp)=-2(H\nablab f+f\nablab H)~, $$
  so
  $$ \dvb\gd_\top^\top+\nablab(\gd(n)^\perp)=-2P\nablab f~, $$
  which gives \eqref{eq:flux1}.

  Multiplying \eqref{eq:dT} and \eqref{eq:Bprime} by $B$ and taking traces, and using that $\tr(B(\nablab u)^*)=\tr(B\nablab u)$, gives
  $$ \tr\bigl(B((d^\nabla\gd)(n,\cdot))_\top^\top\bigr)=2\tr(BB'(\gd))+\tr(B\nablab u)+\tr(\gd_\top^\top B^2)~. $$
  Since $B=H\id-P$, \eqref{eq:trBprime} and \eqref{eq:gauss-lin} show that
  $$ 2\tr(BB'(\gd))=-H\dvb (u)-H\tr(B\gd_\top^\top)+2\dvb(P\nablab f)+2KHf~, $$
  and, by \eqref{eq:CH} and $\tr\gd_\top^\top=2fH$,
  $$ \tr(\gd_\top^\top B^2)=H\tr(B\gd_\top^\top)-2(\det B)Hf~. $$
  Since $-H\dvb u+\tr(B\nablab u)=-\tr(P\nablab u)=-\dvb(Pu)$ by \eqref{eq:divP}, and $K-\det B=-1$, the right-hand side is $-\dvb(Pu)+2\dvb(P\nablab f)-2Hf$, which is \eqref{eq:flux2}.
\end{proof}

\subsection{An integration by parts}
\label{ssc:parts}

We now move to the proof of Lemma \ref{lm:integral}.

We will use an integration by parts formula for vector-valued 1-forms:
\begin{equation}\label{eq:green}
  \int_M\langle d^\nabla\alpha,d^\nabla\beta\rangle dv=\int_M\langle(d^\nabla)^*d^\nabla\alpha,\beta\rangle dv+\int_{\partial M}\sum_{i=1}^2\langle(d^\nabla\alpha)(n,e_i),\beta(e_i)\rangle da~,
\end{equation}
where $(e_1,e_2)$ is an orthonormal frame of $T\partial M$.

For a symmetric $TM$-valued $1$-form $\alpha$ on $\bar M$ and a function $\varphi$ on $\partial M$, we set
$$ w_{\alpha,\varphi} = \alpha(n)^\top-2\nablab\varphi $$ on $\partial M$.
We also use the following notation:
\begin{equation}\label{eq:energy}
  \cQ(\alpha,\varphi)=\int_M\bigl(|d^\nabla\alpha|^2+|\alpha|^2\bigr)dv+\int_{\partial M}\bigl(4H\varphi^2+\langle Pw_{\alpha,\varphi},w_{\alpha,\varphi}\rangle\bigr)da~. 
\end{equation}
This is a quadratic form, and we denote by $\cQ((\alpha,\varphi),(\beta,\psi))$ the associated symmetric bilinear form. Since $H\geq 0$ and $P\geq 0$, $\cQ(\alpha,\varphi)\geq\int_M|\alpha|^2dv$. For the normalized deformation $(\gd,f)$, $w_{\gd,f}$ is the vector field $w$ of Lemma \ref{lm:flux}. 
The following statement is Lemma \ref{lm:integral}, in a slightly extended form that shall be useful in \Cref{ssc:dual}.

\begin{lemma}\label{lm:energy}
Let $(\gd,f)$ be as in Lemma \ref{lm:flux}, $\beta$ a symmetric $TM$-valued $1$-form on $\bar M$, and $\psi$ a function on $\partial M$. Then
\begin{equation}\label{eq:lm_energy_IPP_trace}
  \cQ((\dot{g},f),(\beta,\psi))=\int_{\partial M}\tr(F(\beta^{\top}_{\top}-2\psi B))da,
\end{equation}
where $F\coloneqq ((d^{\nabla}\dot{g})(n,\cdot))^{\top}_{\top}$. If $\beta_\top^\top=2\psi B$ on $\partial M$, then $\cQ((\gd,f),(\beta,\psi))=0$, that is,
\begin{equation*}
  \int_M\bigl(\langle d^\nabla\gd,d^\nabla\beta\rangle+\langle\gd,\beta\rangle\bigr)dv+\int_{\partial M}\bigl(4Hf\psi+\langle Pw,w_{\beta,\psi}\rangle\bigr)da=0~. 
\end{equation*}
\end{lemma}

\begin{proof}
By \eqref{eq:green} and \eqref{eq:W}, the integral over $M$ is equal to
$$ \int_{\partial M}\sum_i\langle(d^\nabla\gd)(n,e_i),\beta(e_i)\rangle da~. $$ We decompose both vectors into their tangent and normal components. Since $\beta_\top^\top$ is self-adjoint, its tangential contribution is $\tr(F\beta_\top^\top)$. By \eqref{eq:flux2},
\begin{align*}
  \tr(F\beta_{\top}^{\top})
  &=\tr\left(F(\beta_{\top}^{\top}-2\psi B)\right)+2\psi\tr(FB)\\
  &=\tr\left(F(\beta_{\top}^{\top}-2\psi B)\right)-4Hf\psi-2\psi\dvb(Pw).
\end{align*}
Since $\beta(e_i)^\perp=\langle e_i,\beta(n)^\top\rangle$, the normal terms add up, using \eqref{eq:flux1}, to $-\langle Pw,\beta(n)^\top\rangle$. Formula \eqref{eq:lm_energy_IPP_trace} follows, since $\int_{\partial M}2\psi\dvb(Pw)da=-\int_{\partial M}\langle Pw,2\nablab\psi\rangle da$. The second part of the statement follows directly.
\end{proof}

This lemma already has a nice direct consequence: the infinitesimal rigidity of hyperbolic manifolds with smooth, convex boundary with respect to their induced metric. This statement was already proved in \cite{MR2208419}, in a very slightly weaker form, since the boundary was supposed to have positive definite shape operator. The proof proposed here however is completely different, and rather simpler.

\begin{theorem}\label{tm:smooth}
Let $\gd_0$ be a first-order hyperbolic deformation of $g$ with $\dot I=0$, and let $v$ be the vector field of Lemma \ref{lm:normalization}, with $v=fn$ on $\partial M$. Then $\gd_0=\cL_{-v}g$ and $fB=0$. In particular, if $B\neq 0$ at every point of $\partial M$, then $v=0$ on $\partial M$, and $\gd_0$ is induced by a first-order isotopy of $\bar M$ fixing $\partial M$.
\end{theorem}

\begin{proof}
By \eqref{eq:bv} with $\sigma=0$, $\gd_\top^\top=2fB$, so Lemma \ref{lm:energy} applies to $(\beta,\psi)=(\gd,f)$, and $\cQ(\gd,f)=0$. All the terms of $\cQ(\gd,f)$ are nonnegative, so they vanish. In particular $\gd=0$, that is, $\gd_0=\cL_{-v}g$, and $2fB=\gd_\top^\top=0$.
\end{proof}




\subsection{Boundary metrics of constant curvature}
\label{ssc:cc-boundary}

Assume now that the boundary components have genus at least $2$ and that $I$ has constant curvature $k$. By the Gauss equation, $k=-1+\det B\geq -1$, and $k<0$ by the Gauss--Bonnet formula; if $k>-1$, then $\det B>0$, so $B>0$. Theorem \ref{tm:smooth} therefore implies that any non-trivial first-order variation of the metric $g$, among hyperbolic metrics for which the boundary metric has constant curvature $k$, induces a non-zero first-order variation of the induced metric on the boundary. Since $\cCC$ and $\cT_{\partial M}$ are manifolds of the same dimension (by the Ahlfors-Bers theorem) this directly leads to the following consequence.

\begin{corollary} \label{cr:Ik}
  The map $I_k:\cCC\to \cT_{\partial M}$ is a local diffeomorphism.
\end{corollary}

This statement was also known as a consequence of the main result in \cite{MR2208419}, but the proof is quite different, and simpler.



%% file: induced4.tex
\section{Interior estimates from boundary data}
\label{sc:estimates}

The main goal of this section is to prove \Cref{lm:hessian,lm:integrated}, then to deduce \Cref{tm:induced}. We first define the metric on $\cCC\setminus\cF$ which appears in their statements.

\subsection{A metric on $\cCC$ off the Fuchsian locus}
\label{ssc:metric}

It will simplify the estimates and arguments below to introduce a new Riemannian metric in the complement of the Fuchsian locus $\cF$ on the space $\cCC$. The norm of a tangent vector $\gd\in T_g\cCC$ will be the smallest $L^2$ norm, on the convex core of $(M,g)$, of the symmetric $2$-tensors representing $\gd$. 

We use the following facts from Section \ref{ssc:holonomy}. Let $g_*\in\cCC$, and let $U$, $\cW$, $(m_g)_{g\in U}$, $(\dev_g)_{g\in U}$ and $(\rho_g)_{g\in U}$ be as in \eqref{eq:ET}, with $N_{-1/2}(g_*)\subset\cW$. After reducing $U$, for every $g\in U$, the manifold $(\cW,m_g)$ contains a compact domain which is isometric to $N_{-1/2}(g)$ by a diffeomorphism compatible with the markings. We identify $N_{-1/2}(g)$ with this domain, so that $C(g)$ and $N_k(g)$, for $k\in(-1,-\frac12]$, are subsets of $\cW$.

Let $\Lambda_g$ be the limit set of $\rho_g(\Gamma_{g_*})$. A point of the preimage of $N_{-1/2}(g)$ in $\tilde\cW$ projects to a point of $C(g)$ if and only if $\dev_g$ maps it to a point of $\CH(\Lambda_g)$. Moreover, $N_k(g)$ depends smoothly on $g$: for $g_0\in U$ and $k\in(-1,-\frac12]$, there is a smooth family of embeddings $\Theta_g:N_k(g_0)\to\cW$, for $g$ close to $g_0$, such that $\Theta_{g_0}$ is the inclusion and $\Theta_g(N_k(g_0))=N_k(g)$. The metric induced by $(-k)\Theta_g^*m_g$ on $\partial N_k(g_0)$ is hyperbolic, and its isotopy class is $I_k(g)\in \cT_{\partial M}$.

Let $g\in U$ and $\xi\in T_g\cCC$. We denote by $\dot m_g(\xi)$ the symmetric $2$-tensor $\partial_rm_{g_r}|_{r=0}$ on $\cW$, where $(g_r)_{r\in [0,r_0]}$ is a smooth path in $U$ with $g_0=g$ and $\partial_rg_r|_{r=0}=\xi$. It is linear in $\xi$, and smooth in $(g,\xi)$. Let $O$ be an open subset of $N_{-1/2}(g)$. We say that a symmetric $2$-tensor $\bar g$ on $O$ {\em represents} $\xi$ on $O$ if
$$ \bar g=\dot m_g(\xi)+\cL_Xm_g\quad\text{on }O $$
for a vector field $X$ in $H^1_{loc}$ on $O$. This notion does not depend on the choices made in \eqref{eq:ET}.


\begin{definition}\label{df:metric}
Let $g\in\cCC\setminus\cF$ and $\xi\in T_g\cCC$. We put
\begin{equation}\label{eq:metric}
  \|\xi\|_{\cCC}^2=\inf_{X}\int_{C(g)}|\dot{m}_g(\xi)+\cL_Xm_g|^2_{m_g}dv_{m_g},\qquad X\in H^1_{\loc}(\interior C(g),TM),
\end{equation}
where the infimum is over the tensors $\bar g=\dot m_{g}(\xi)+\cL_Xm_g$ representing $\xi$ on the interior of $C(g)$.
\end{definition}

Here and below, the norms and the volume forms are those of $m_g$. The infimum is finite, since $\dot m_g(\xi)$ represents $\xi$ and is bounded on $C(g)$. On the Fuchsian locus, $C(g)$ has measure zero, which is why we only consider $\cCC\setminus\cF$. By construction, if $N\subset N_{-1/2}(g)$ is a compact domain which contains $C(g)$, and if $\dot g$ represent $\xi$ on the interior of $N$, then
\begin{equation}\label{eq:comparison}
  \|\xi\|_{\cCC}^2\leq\int_N|\dot g|_{m_g}^2dv_{m_g}~.
\end{equation}
We will use below that, if $N=N_k(g)$ and $\dot g$ is a normalized deformation, the right-hand side is at most $\cQ(\gd,f)$ (defined in \eqref{eq:energy}), while the left-hand side does not depend on $k$.

We will use below Korn's inequality, in the following form. Let $D$ be a compact domain with smooth boundary in a Riemannian manifold with metric $m$. There is a constant $C$ such that, for every vector field $X$ of class $H^1$ on $D$,
\begin{equation}\label{eq:korn}
  \int_D\|\nabla X\|_m^2dv_m\leq C\int_D\bigl(\|\cL_Xm\|_m^2+\|X\|_m^2\bigr)dv_m~.
\end{equation}
This follows from the Euclidean case \cite{nitsche,kondratiev-oleinik}, applied in coordinate charts.

We will also use that a vector field $X$ of class $H^1_{loc}$ with $\cL_Xm=0$ is a smooth Killing field. Indeed, the first variation of the Levi-Civita connection along $\cL_Xm$ is $(y,z)\mapsto\nabla^2_{y,z}X+R(X,y)z$, so $\nabla^2_{y,z}X=-R(X,y)z$ in the sense of distributions, and $X$ is smooth by induction.



\begin{lemma}\label{lm:korn}
  Let $g_*\in\cCC$, let $U$, $\cW$ and $(m_g)_{g\in U}$ be as above, and let $D\subset\cW$ be a compact connected domain with smooth boundary such that $\pi_1D\to\pi_1M$ is onto. Let $(g_n,\gd_n)_{n\in \N}$ be a sequence which converges to $(g,\gd)$ in $T\cCC$, with $g\in U$, and let $X_n$ be vector fields of class $H^1$ on $D$ such that the tensors $\bar g_n=\dot m_{g_n}(\gd_n)+\cL_{X_n}m_{g_n}$ are bounded in $L^2(D)$. Then a subsequence of $(X_n)_{n\in \N}$ converges weakly in $H^1(D)$ to a vector field $X$, and $\bar g=\dot m_g(\gd)+\cL_Xm_g$ satisfies
  $$ \int_D\|\bar g\|_{m_g}^2dv_{m_g}\leq\liminf_{n\to\infty}\int_D\|\bar g_n\|_{m_{g_n}}^2dv_{m_{g_n}}~. $$
  Moreover, if $\bar g=0$, then $\gd=0$.
\end{lemma}

\begin{proof}
We first prove the last assertion, for any vector field $X$ of class $H^1$ on $D$ such that $\dot m_g(\gd)+\cL_Xm_g=0$. Let $\tilde D\subset\tilde\cW$ be the preimage of the interior of $D$. It is connected, since $\pi_1D\to\pi_1M$ is onto. Let $\tilde X$ be the lift of $X$ to $\tilde D$, let $(g_r)_{r\in [0,r_0]}$ be a smooth path with $g_0=g$ and $\partial_rg_r|_{r=0}=\gd$, and let $\hat X$ be the vector field on $\tilde D$ such that
$$ d\dev_g(\hat X)=\frac d{dr}\dev_{g_r}|_{r=0}+d\dev_g(\tilde X)~. $$
Since the lift of $m_{g_r}$ is the pull-back of the hyperbolic metric by $\dev_{g_r}$, the lift of $\dot m_g(\gd)+\cL_Xm_g$ is the Lie derivative of the lift of $m_g$ along $\hat X$. So $\hat X$ is a Killing field, and, since $\tilde D$ is connected, $d\dev_g(\hat X)=\mathsf a\circ\dev_g$ for a Killing field $\mathsf a$ of $\HH^3$. For $\gamma\in\Gamma_{g_*}$, let $\zeta(\gamma)$ be the Killing field of $\HH^3$ which is the velocity at $r=0$ of the path $\rho_{g_r}(\gamma)\rho_g(\gamma)^{-1}$ of isometries. Differentiating \eqref{eq:ET} along $(g_r)$, and using that $\tilde X$ is invariant under $\gamma$, we obtain that
$$ \mathsf a=\rho_g(\gamma)_*\mathsf a+\zeta(\gamma) $$
on $\dev_g(\tilde D)$, hence on $\HH^3$. This means that the representations
$$ \gamma\mapsto\exp(-r\mathsf a)\rho_{g_r}(\gamma)\exp(r\mathsf a)~, $$
which are conjugate to $\rho_{g_r}$, have zero derivative at $r=0$. So the path of the holonomy representations of the metrics $g_r$, in the character variety, has zero velocity at $r=0$. Since the holonomy map is a local diffeomorphism (Section \ref{sc:background}), $\gd=0$.

The same argument, with $\gd=0$ and a constant path, shows that if $Y$ is a vector field of class $H^1$ on $D$ with $\cL_Ym_g=0$, then its lift $\tilde Y$ satisfies $d\dev_g(\tilde Y)=\mathsf a\circ\dev_g$, where $\mathsf a=\rho_g(\gamma)_*\mathsf a$ for all $\gamma\in\Gamma_{g_*}$. So the flow of $\mathsf a$ commutes with $\rho_g(\Gamma_{g_*})$. Since this group is not elementary, its centralizer is trivial, so that $\mathsf a=0$ and $Y=0$.

We now prove that $(X_n)_{n\in \N}$ is bounded in $H^1(D)$. Otherwise, after passing to a subsequence, the $H^1$ norm $t_n$ of $X_n$ tends to infinity. Let $Y_n=X_n/t_n$. Since $(\bar g_n)_{n\in \N}$ is bounded in $L^2(D)$ and $\dot m_{g_n}(\gd_n)$ is bounded on $D$, $\cL_{Y_n}m_{g_n}\to 0$ in $L^2(D)$. Since $m_{g_n}\to m_g$ in $C^1$ on $D$ and $(Y_n)_{n\in \N}$ is bounded in $H^1(D)$, also $\cL_{Y_n}m_g\to 0$ in $L^2(D)$. After passing to a subsequence, $(Y_n)_{n\in \N}$ converges weakly in $H^1(D)$, and strongly in $L^2(D)$, to a vector field $Y$ with $\cL_Ym_g=0$. So $Y=0$, and \eqref{eq:korn}, for $m_g$, shows that $Y_n\to 0$ in $H^1(D)$. This is a contradiction, since the $H^1$ norm of $Y_n$ is $1$.

So a subsequence of $(X_n)_{n\in \N}$ converges weakly in $H^1(D)$ to a vector field $X$. Since $\dot m_{g_n}(\gd_n)$ and $m_{g_n}$ converge to $\dot m_g(\gd)$ and $m_g$ in $C^1$ on $D$, $(\bar g_n)_{n\in \N}$ converges weakly in $L^2(D)$ to $\bar g$, and the inequality follows.
\end{proof}

\begin{proposition}\label{pr:metric}
For every $g\in\cCC\setminus\cF$, $\|\cdot\|_{\cCC}^2$ is a positive definite quadratic form on $T_g\cCC$. The function $(g,\gd)\mapsto\|\gd\|_{\cCC}$ is lower semicontinuous on $T(\cCC\setminus\cF)$. On every compact subset of $\cCC\setminus\cF$, it is bounded from above and from below by positive multiples of the norm of any smooth Riemannian metric on $\cCC$.
\end{proposition}

\begin{proof}
  The function $\gd \to \|\cdot\|_{\cCC}^2$ is a quadratic form by construction, as
  \begin{equation*}
    \|\xi\|_{\cCC}^2=\|\proj_{E_g^{\perp}}\dot{m}_g(\xi)\|^2_{L^2},
  \end{equation*}
  where $E_g$ is the subspace of tensors of the form $\cL_X m_g$ with $X\in H^1_{\loc}$ and $\proj$ denotes the orthogonal projection.


  Let $(g_n,\gd_n)_{n\in \N}$ be a sequence which converges to $(g,\gd)$ in $T(\cCC\setminus\cF)$, such that $\|\gd_n\|_{\cCC}\to \ell$. We will show that $\|\gd\|_{\cCC}\leq\ell$. 
  Let $\bar g_n=\dot m_{g_n}(\gd_n)+\cL_{X_n}m_{g_n}$ represent $\gd_n$ on the interior of $C(g_n)$, with
$$ \int_{C(g_n)}|\bar g_n|^2dv\leq\|\gd_n\|_{\cCC}^2+\frac1n~. $$

$C(g)$ is the union of a sequence of compact connected domains $D_j, j\in \N$, with smooth boundary, each contained in the interior of the next one, such that $\pi_1D_j\to\pi_1M$ is onto. For every $j\in \N$, $D_j$ is contained in the interior of $C(g_n)$ for $n$ large. By Lemma \ref{lm:korn}, after passing to a subsequence, $(X_n)_{n\in \N}$ converges weakly in $H^1(D_j)$ for every $j$. The limits define a vector field $X$ of class $H^1_{loc}$ on the interior of $C(g)$, and $\bar g=\dot m_g(\gd)+\cL_Xm_g$ satisfies $\int_{D_j}|\bar g|^2dv\leq\ell^2$ for every $j$. So
$$ \|\gd\|_{\cCC}^2\leq\int_{C(g)}|\bar g|^2dv\leq\ell^2~. $$
This proves the lower semicontinuity. Moreover, if $\|\gd\|_{\cCC}=0$, this argument, applied to the constant sequence $(g,\gd)$, gives a vector field $X$ such that $\dot m_g(\gd)+\cL_Xm_g=0$ on $D_1$, and $\gd=0$ by Lemma \ref{lm:korn}. So $\|\cdot\|_{\cCC}^2$ is positive definite.

Let $\cK\subset\cCC\setminus\cF$ be compact, and let $|\cdot|_0$ be the norm of a smooth Riemannian metric on $\cCC$. The set of the $(g,\gd)$ with $g\in\cK$ and $|\gd|_0=1$ is compact, and $\|\cdot\|_{\cCC}$ is positive and lower semicontinuous on this set, so it is bounded from below by a positive constant. For the upper bound, it is enough to consider $g$ close to a point $g_*$ of $\cK$, since $\cK$ is compact. With the families of \eqref{eq:ET} for $g_*$, $\|\gd\|_{\cCC}^2$ is at most the integral of $|\dot m_g(\gd)|^2$ over $N_{-1/2}(g)=\Theta_g(N_{-1/2}(g_*))$, which is a continuous function of $(g,\gd)$.
\end{proof}

We denote by $g_{\cCC}$ the field of scalar products on $\cCC\setminus\cF$ with norm $\|\cdot\|_{\cCC}$. By Proposition \ref{pr:metric}, if $(g_t)_{t\in[a,b]}$ is a piecewise $C^1$ path in $\cCC\setminus\cF$, then the function $t\mapsto\|\partial_tg_t\|_{\cCC}$ is lower semicontinuous on the intervals where the path is $C^1$, and bounded. For $g,g'\in\cCC\setminus\cF$, we denote by $d_{\cCC}(g,g')$ the infimum of the lengths of the piecewise $C^1$ paths from $g$ to $g'$ in $\cCC\setminus\cF$ (or $+\infty$ if there is no such path). By the last assertion of Proposition \ref{pr:metric}, $d_{\cCC}$ is a distance, and it is locally bi-Lipschitz equivalent to the distance of any smooth Riemannian metric. So $d_{\cCC}$ is continuous, and, if $\cK\subset\cCC\setminus\cF$ is compact, then
$$ \cK_{2r}=\{g\in\cCC\setminus\cF~:~d_{\cCC}(g,\cK)\leq 2r\} $$
is compact for $r>0$ small enough.

\subsection{The second variation of the dual volume}
\label{ssc:dual}

In this subsection, $(g_t)_{t\in [0,t_0]}$ is a smooth family of hyperbolic metrics on $\bar M$, smooth up to the boundary, such that $\partial M$ is convex for $g_t$ for all $t\in [0,t_0]$. We denote by $I_t$, $B_t$, $H_t$, $P_t$ and $da_t$ the induced metric, the shape operator, the mean curvature, the operator $P=H\id-B$ and the area form of $\partial M$ for $g_t$, and by $\sigma_t$ the field of endomorphisms of $T\partial M$ such that $\partial_tI_t=I_t(\sigma_t\cdot,\cdot)$.

The dual volume appeared for convex cores of convex co-compact manifolds in \cite{MR2569616},\cite[\S 5.3.5]{review}, and was studied extensively for domains with smooth boundary by Mazzoli in \cite{mazzoli2018,mazzoli2019-1}. The dual volume of $(\bar M,g_t)$ is defined as 
$$ V^*(g_t)=V(g_t)-\frac12\int_{\partial M}H_t\,da_t~, $$
where $V(g_t)$ is the volume of $(M,g_t)$. With our convention for $B$, the ``Schl\"afli formula''  \cite[Theorem 2]{sem,sem-era} is
$$ \frac{d}{dt}V(g_t)=\frac12\int_{\partial M}(\partial_tH_t+\frac12\tr(\sigma_tB_t))da_t~. $$
Since $\partial_t(da_t)=\frac12\tr(\sigma_t)da_t$ and $P_t=H_t\id-B_t$, it follows that
\begin{equation}\label{eq:schlafli}
  \frac{d}{dt}V^*(g_t)=-\frac14\int_{\partial M}\tr(\sigma_tP_t)\,da_t~.
\end{equation}

\begin{lemma}\label{lm:second-variation}
Assume that $\sigma_t$ is traceless and divergence-free for $I_t$, for every $t$. Then
\begin{align*}
  \frac{d}{dt}V^*(g_t)&=\frac14\int_{\partial M}\tr(\sigma_tB_t)\,da_t~,\\
  8\frac{d^2}{dt^2}V^*(g_t)&=\cQ(\gd,f)-\frac12\int_{\partial M}H_t|\sigma_t|^2da_t+2\int_{\partial M}\tr\bigl((\partial_t\sigma_t)B_t\bigr)da_t~,
\end{align*}
where $(\gd,f)$ is the normalized deformation of $\partial_sg_s|_{s=t}$, and $\cQ$ is defined with the metric $g_t$.
\end{lemma}

\begin{proof}
Since $\tr(\sigma_t)=0$, we have $\tr(\sigma_tP_t)=-\tr(\sigma_tB_t)$, and the first formula is \eqref{eq:schlafli}. Moreover $\partial_t(da_t)=0$, so
$$ 4\frac{d^2}{dt^2}V^*(g_t)=\int_{\partial M}\tr\bigl((\partial_t\sigma_t)B_t\bigr)da_t+\int_{\partial M}\tr(\sigma_t\partial_tB_t)\,da_t~. $$
We now fix $t$ and drop it from the notation. The tensor $\gd_0=\partial_sg_s|_{s=t}$ is a first-order hyperbolic deformation of $g$ with $\dot I=\sigma$, so the results of Section \ref{sc:rigidity} apply to its normalized deformation $(\gd,f)$. We will show that
\begin{equation}\label{eq:energy-shape}
  \cQ(\gd,f)=2\int_{\partial M}\tr(\sigma\partial_tB_t)\,da+\frac12\int_{\partial M}H|\sigma|^2da~,
\end{equation}
since the second equation in Lemma \ref{lm:second-variation} then follows.

Let $F\coloneqq ((d^\nabla\gd)(n,\cdot))_\top^\top$. Since $\dot{g}_{\top}^{\top}-2fB=\sigma$, \Cref{lm:energy} gives
\begin{equation*}
  \cQ(\gd,f)=\int_{\partial M}\tr(\sigma F)\,da~.
\end{equation*}

Subtracting twice \eqref{eq:Bprime} from \eqref{eq:dT}, we find that
$$ F=2B'(\gd)+(\nablab u)^*-B\gd_\top^\top+2\gd_\top^\top B~. $$
As seen in the proof of Lemma \ref{lm:flux},
$$ B'(\gd)=\partial_tB_t-\hess f+f(\id-B^2)~. $$
Using \eqref{eq:bv} and the fact that $\tr(\sigma)=0$, the terms in $f\tr(\sigma B^2)$ cancel, and
$$ \tr(\sigma F)=2\tr(\sigma\partial_tB_t)-2\tr(\sigma\hess f)+\tr(\sigma(\nablab u)^*)+\tr(\sigma^2B)~. $$
Since $\sigma$ is self-adjoint and divergence-free,
$$ \tr(\sigma\hess f)=\dvb(\sigma\nablab f)~,\qquad \tr(\sigma(\nablab u)^*)=\dvb(\sigma u)~, $$
and the integrals of these two terms vanish. Since $\sigma$ is self-adjoint and traceless, $\sigma^2=\frac12|\sigma|^2\id$, so $\tr(\sigma^2B)=\frac12H|\sigma|^2$. This proves \eqref{eq:energy-shape}.
\end{proof}

\subsection{The Hessian of $\cV^*_k$}
\label{ssc:hessian}

For $k\in (-1,-1/2]$, recall that $J_k=I_k^{-1}$ and
\begin{equation*}
  \cV_k^*\colon\cT_{\partial M}\to\R
\end{equation*}
is defined by $\cV_k^*(h)=V_k^*(J_k(h))=V^*(N_k(J_k(h)))$, for $h\in\cT_{\partial M}$.

For fixed $k$, the marked domains $N_k(g)$ depend smoothly on $g$, as recalled in \Cref{ssc:metric}. Their volume and the total mean curvature of their boundary therefore vary smoothly, and $\cV_k^*$ is smooth. Our goal is to obtain a lower bound for its Weil--Petersson Hessian, uniform as $k\to -1$. It will follow from controlling the second variation formula (\Cref{lm:second-variation}). It separates the Hessian into an energy term, controlling the norm introduced in \Cref{ssc:metric}, and two boundary correction terms. We will bound these boundary terms uniformly by a multiple of the squared Weil--Petersson norm of the tangent vector.

For $h\in\cT_{\partial M}$ and $q\in T_h\cT_{\partial M}$, the Weil--Petersson norm of $q$ is denoted $|q|_{\WP}$. If $h_0$ is a hyperbolic metric in the class $h$, let $\sigma_q$ denote the traceless and divergence-free field of endomorphisms representing $q$ at $h_0$. Also, the pointwise norm of a field of endomorphism $\sigma$ is denoted $|\sigma|$.

The variation formulas of \Cref{ssc:dual} apply when the boundary metric varies through traceless divergence-free tensors. The following lemma produces such a normalization along a Weil--Petersson geodesic, and provides bounds for the corresponding tensor $\sigma_0$ and its derivative.

\begin{lemma}\label{lm:horizontal}
  Let $\cK\subset\cT_{\partial M}$ be compact. There exist constants $C_1,C_2>0$ with the following property. Let $(h_t)_{t\in [0,t_0]}$ be a smooth family of hyperbolic metrics on $\partial M$ such that $t\mapsto\gamma(t)=[h_t]$ is a Weil--Petersson geodesic with $\gamma(0)\in\cK$, and let $q=\dot\gamma(0)$. There is a smooth family $(\psi_t)_{t\in [0,t_0]}$ of self-diffeomorphisms of $\partial M$, with $\psi_0=\id$, such that
  \begin{equation*}
    \partial_t(\psi_t^*h_t)=(\psi_t^*h_t)(\sigma_t\cdot,\cdot),
  \end{equation*}
  where $\sigma_t$ is traceless and divergence-free for $\psi_t^*h_t$. Moreover, $\sigma_0=\sigma_q$, and
  \begin{equation}\label{eq:lm_horizontal}
    \max_{\partial M} |\sigma_0|\leq C_1|q|_{\WP},\qquad \max_{\partial M}|\dot\sigma_0|\leq C_2|q|^2_{\WP}.
  \end{equation}
\end{lemma}

\begin{proof}
   The fact that a first-order deformation of a hyperbolic metric (among hyperbolic metrics) can be normalized in the form of traceless and divergence-free vector-valued 1-form $\sigma_t$ follows from the facts recalled in \ref{ssc:deformations_hyperbolic_metrics}. The bounds on $|\sigma_0|$ and $|\dot\sigma_0|$ then follow by homogeneity from the compactness of the space of unit-velocity geodesic rays starting from a point.
\end{proof}

\begin{lemma}\label{lm:uniform}
  For every compact $K\subset\cCC$, the sets $I_k(K)$, $-1<k\leq -1/2$, lie in one compact subset of $\cT_{\partial M}$. Moreover, there is a constant $H_K>0$ such that, for all $g\in K$ and all $k\in (-1,-1/2]$,
  \begin{equation}
    \int_{\partial N_k(g)}H\, da\leq H_K.
  \end{equation}
\end{lemma}

\begin{proof}
  The map $$\widetilde{I}\colon\cCC\times [-1,0)\to\cT_{\partial M}\colon (g,k)\mapsto I_k(g),$$
  with the notation $I_{-1}\coloneqq I$, is continuous: for $k\in (-1,0)$, by smooth dependence of $k$-surfaces, and at $k=-1$, because $I_k\to I$ uniformly on compacts (see \Cref{lem:covector_limit}). Thus, $\widetilde{I}(K\times [-1,-1/2])$ is compact, and each $I_k(K)$, for $k\in (-1,-1/2]$, is contained in it.

  For the second part, we use~\cite[Proposition 2.6]{mazzoli2018}. It states that, if $N\subseteq N'$ are two compact convex subsets of $(M,g)$, then $V^*(N)\geq V^*(N')$. Thus,
  \begin{equation}\label{eq:lm_uniform_monotone}
    \int_{\partial N} H\,da=2(V(N)-V^*(N))\leq 2(V(N')-V^*(N'))=\int_{\partial N'}H\,da.
  \end{equation}
  Therefore, for all $g\in\cCC$ and all $k\in (-1,-1/2]$, we have
  \begin{equation}\label{eq:lm_uniform_monotone2}
    \int_{\partial N_k(g)} H\,da\leq\int_{\partial N_{-1/2}(g)}H\,da.
  \end{equation}
  Since $\partial N_{-1/2}(g)$ depends smoothly on $g$, the right-hand-side is continuous in $g$, hence uniformly bounded over $K$.
\end{proof}

\begin{remark}[Bounding the total mean curvature]\label{rem:alternative_argument_lm_uniform}
  Another argument for the uniform bound on the total mean curvature can be obtained by combining~\cite[Proof of Proposition 2.4]{mazzoli2018} and \cite{MR3732685}. Indeed, the latter gives uniform bounds on the length of the bending lamination, while the former expresses the total mean curvature on the boundary of distance neighborhoods of the convex core in terms of that length and of the topology of $\partial M$, and $N_{-1/2}(g)$ is always contained in the $R$-neighborhood of the convex core, for $R=\rm{arctanh}(1/\sqrt{2})$, independently of $g$~\cite[Lemma 6.17]{MR3035326} (see also \cite[Lemma 2.5.1]{MR1775215} and \cite[Remark 4.5]{MR4855763}).
  
  When $M$ has incompressible boundary, this actually gives a uniform bound on the total mean curvature that does not depend on $K$~\cite[Theorem 4.4]{MR3732685}. For compressible boundary, this still gives a bound, but it depends on the minimum injectivity radius of elements of the compact image $I(K)$~\cite[Theorem 4.3]{MR3732685}.
\end{remark}

We now combine these bounds with the variations formulas of \Cref{ssc:dual}. The first variation gives a uniform bound for $d\cV^*_{k}$. In the second variation, the energy controls $\|(dJ_k)_h(q)\|^2_{\cCC}$, while the remaining terms are bounded in absolute value by a uniform multiple of $|q|^2_{\WP}$. This yields the following estimate.

\lemHessian*

\begin{proof}
    Let $H_{\cK}$ be the uniform bound on the total mean curvature for metrics in $\cK$, from \Cref{lm:uniform}. Let $C_1,C_2>0$ be given by \Cref{lm:horizontal} for the closure of $\bigcup_{k\in (-1,-1/2]}I_k(\cK)$ in $\cT_{\partial M}$, which is compact by \Cref{lm:uniform}. These constants depend only on $\cK$ and are independent of $k$.

    Fix $k$, $h$ and $q$ as in the statement, and let $\gamma(t)=\exp_h(tq)$, defined for $t$ close to zero. We will realize the domains $N_k(J_k(\gamma(t)))$ as a family of metrics on a single fixed manifold, with horizontal boundary variation. This will allow us to apply the variation formulas from \Cref{lm:second-variation}.
    
    Put
    \begin{equation*}
      g(t)\coloneqq J_k(\gamma(t)),\qquad g_*\coloneqq g(0),\qquad N_*\coloneqq N_k(g_*),
    \end{equation*}
    then $(dJ_k)_h(q)=g'(0)$.
    
    Following \Cref{ssc:holonomy}, let $\cW$ be an open subset of $M$ containing $N_*$, let $m_g$ be a hyperbolic metric on $\cW$ representing $g$ and chosen smoothly in $g$. Choose a smooth family of smooth embeddings $\Theta_g\colon N_*\to\cW$, defined for $g$ in some small neighborhood $U$ of $g_*$, with $\Theta_{g_*}$ the inclusion and, for $g\in U$, $\Theta_g(N_*)=N_k(g)$.
    
    For $t$ close to zero, let
    \begin{equation*}
      \mu_t\coloneqq\Theta_{g(t)}^*m_{g(t)}.
    \end{equation*}
    Then $\Theta_{g(t)}\colon (N_*,\mu_t)\to (N_k(g(t)),m_{g(t)})$ is a smooth family of isometries. Consider the induced boundary hyperbolic metric
    \begin{equation*}
      h_t\coloneqq (-k)\mu_t\restr{T\partial N_*},
    \end{equation*}
    with isotopy class $[h_t]=I_k(g(t))=\gamma(t)$. Apply \Cref{lm:horizontal} to normalize the variation of $h_t$. Let $\psi_t$ be the resulting self-diffeomorphism of $\partial N_*$ and $\sigma_t$ the traceless divergence-free for $\psi_t^*h_t$. Extend (smoothly) the boundary isotopy $\psi_t$ to an isotopy $\hat{\psi}_t$ of $N_*$ supported in a collar of $\partial N_*$, and set $\sg_t\coloneqq\hat{\psi}_t^*\mu_t$. This gives a smooth family $(\sg_t)_t$ of hyperbolic metrics on $N_*$, with
    \begin{equation*}
      V^*(\sg_t)=\cV_k^*(\gamma(t)),\qquad I_t=(-k)^{-1}\psi_t^*h_t,
    \end{equation*}
    where $I_t$ is the (non-rescaled) induced metric of $\sg_t$ on $\partial N_*$. Also, $\partial_t I_t=I_t(\sigma_t\cdot,\cdot)$ with the same traceless divergence-free $\sigma_t$ (the rescaling has no effect on this relation).
    
    Therefore, we will be able to apply \Cref{lm:second-variation} to $\sg_t$. We check that it still represents $g'(0)$,
    \begin{equation*}
      \partial_t\sg_t\restr{0}=\partial_t\left(\hat{\psi}_t^*\Theta^*_{g(t)}m_{g(t)}\right)\!\restr{0}=\dot{m}_{g(0)}(g'(0))+\cL_Z m_{g_*}
    \end{equation*}
    where $Z=\partial_t(\Theta_{g(t)}\circ\hat{\psi}_t)\restr{0}$. Let $(\dot{g},f)$ be the normalized deformation of $\partial_t\sg_t\restr{0}$, where $\dot{g}=\partial_t\sg_t\restr{0}+\cL_v\sg_0$ with $v$ the normalizing vector field, see \Cref{sc:rigidity}. Thus,
    \begin{equation*}
      \dot{g}=\dot{m}_{g_*}(g'(0))+\cL_{Z+v}m_{g_*},
    \end{equation*}
    and $\dot{g}$ represents $g'(0)$ on the interior of $N_*$; see \Cref{ssc:metric}. Since $C(g_*)\subset N_*$ and by \Cref{df:metric}, we have
    \begin{equation}\label{eq:lm:hessian_energy}
      \|g'(0)\|_{\cCC}^2\leq\int_{N_*}\|\dot{g}\|^2_{\sg_0}dv_{\sg_0}\leq\cQ(\dot{g},f),
    \end{equation}
    where the second inequality follows from the definition of $\cQ$, as each of the other terms in it are nonnegative, see \eqref{eq:energy}.

    The variation formulas from \Cref{lm:second-variation} at $t=0$ yield
    \begin{equation}\label{eq:lm:hessian_first_variation}
      (d\cV^*_k)_h(q)=\frac{d}{dt}(V^*(\sg_t))\restr{0}=\frac{1}{4}\int_{\partial N_*}\tr(\sigma_qB)da,
    \end{equation}
    where $\sigma_q=\sigma_0$, and
    \begin{equation}\label{eq:lm:hessian_second_variation}
      8(\cV_k^*\circ\gamma)''(0)=\cQ(\dot{g},f)-\frac{1}{2}\int_{\partial N_*}H |\sigma_q|^2 da+2\int_{\partial N_*}\tr(\dot{\sigma}_0B)da,
    \end{equation}
    with all boundary data taken for the induced metric $I_0$.

    First, convexity gives $B\geq 0$, hence $|B|\leq H$, hence \eqref{eq:lm:hessian_first_variation} gives, by Cauchy--Schwarz,
    \begin{equation*}
      |(d\cV^*_k)_h(q)|\leq\frac{1}{4}\int_{\partial N_*}|\tr(\sigma_qB)|da\leq\frac{1}{4}\int_{\partial N_*}|\sigma_q|H\, da\leq \frac{C_1H_{\cK}}{4}|q|_{\WP},
    \end{equation*}
    by \Cref{lm:horizontal,lm:uniform}, proving the first bound in the statement.

    For the same reason, $|\tr(\dot\sigma_0B)|\leq|\dot\sigma_0|H\leq C_2 H |q|_{\WP}^2$ and $|\sigma_q|\leq C_1|q|_{\WP}$, hence
    \begin{equation*}
      2\int_{\partial N_*}\tr(\dot\sigma_0 B)da\geq -2H_{\cK}C_2|q|_{\WP}^2,\qquad -\frac{1}{2}\int_{\partial N_*}H|\sigma_q|^2da\geq -\frac{1}{2}H_{\cK}C_1^2|q|_{\WP}^2.
    \end{equation*}
    Therefore, plugging the above two inequalities and \eqref{eq:lm:hessian_energy} into \eqref{eq:lm:hessian_second_variation}, and dividing by $8$, gives
    \begin{equation*}
      (\cV_k^*\circ\gamma)''(0)\geq \frac{1}{8}\|g'(0)\|_{\cCC}^2-\frac{H_{\cK}}{8}\left(\frac{C_1^2}{2}+2C_2\right)|q|_{\WP}^2.
    \end{equation*}
    Recall that $g'(0)=(dJ_k)_h(q)$. Also, $(\cV_k^*\circ\gamma)''(0)=\hess_{\WP}(\cV_k^*)(q,q)$ since $\gamma$ is a $\WP$ geodesic. This proves the second bound in the statement with the constants
    \begin{equation}\label{eq:lm:hessian_constants}
      a_1\coloneqq\frac{1}{8},\qquad a_2\coloneqq\frac{H_{\cK}}{8}\left(\frac{C_1^2}{2}+2C_2\right),\qquad a_3\coloneqq\frac{C_1H_{\cK}}{4}.
    \end{equation}
\end{proof}

We can now turn to the integrated form of this Hessian estimate.

\lemIntegrated*

\begin{proof}
  Let $a_1,a_2,a_3$ be given by \Cref{lm:hessian} for the compact subset $\cK_{2r}$ of $\cCC\smallsetminus\cF$. Choose $\delta>0$ satisfying
  \begin{equation*}
    2a_3\delta+a_2\delta^2<4a_1 r^2.
  \end{equation*}
  Let $k\in (-1,-1/2]$. Let $g_0\in\cK$, $g_1\in\cCC$ be such that
  $$d\coloneqq d_{\WP}(I_k(g_0),I_k(g_1))<\delta~.$$
  Assume $d>0$, as the result holds for $d=0$ by injectivity of $I_k$. Let $\gamma$ be the constant-velocity Weil--Petersson geodesic from $I_k(g_0)$ to $I_k(g_1)$, thus $|\gamma'(t)|_{\WP}=d$ for all $t\in [0,1]$.
  
  Write $g\coloneqq J_k\circ\gamma$ and $\phi\coloneqq \cV^*_k\circ\gamma$. Let $\tau\in [0,1]$ be the largest time such that $g([0,\tau])$ is contained in $\cK_{2r}$. We have $\tau>0$ since $g(0)\in\cK$. Thus, on $[0,\tau]$, \Cref{lm:hessian} yields
  \begin{equation}\label{eq:lemIntegrated_inequality1}
    |\phi'|\leq a_3d~, 
  \end{equation}
  \begin{equation}\label{eq:lemIntegrated_inequality2}
  \phi''\geq a_1\|g'(t)\|_{\cCC}^2-a_2d^2~,
  \end{equation}
  and integrating over $[0,t]$, for $t\in [0,\tau]$, gives, using \ref{eq:lemIntegrated_inequality2} and then \ref{eq:lemIntegrated_inequality1}:
  \begin{equation}\label{eq:lemIntegrated_inequality_2}
    \begin{aligned}
      a_1d_{\cCC}(g(0),g(t))^2&\leq a_1\left(\int_{0}^{t}\|g'(s)\|_{\cCC}ds\right)^2\leq a_1 t\int_0^t \|g'(s)\|^2_{\cCC}ds\\
    &\leq t \int_0^t \phi''(s)ds+a_2t^2d^2 = t(\phi'(t)-\phi'(0))+a_2t^2d^2\\
    &\leq 2a_3\delta+a_2\delta^2<4a_1r^2,
    \end{aligned}
  \end{equation}
  thus $d_{\cCC}(g(t),\cK)<2r$ for all $t\in [0,\tau]$, hence $g(\tau)$ lies in the interior of $\cK_{2r}$. By continuity of $g$, $\tau<1$ would contradict maximality of $\tau$, hence $\tau=1$, proving (1). Setting $t=1$ in \eqref{eq:lemIntegrated_inequality_2} proves (2), using that $\phi'(i)=(d\cV_k^*)_{\gamma(i)}(\dot\gamma(i))$ for $i=0,1$.
\end{proof}

\subsection{Induced metric rigidity}\label{ssc:induced_metric_rigidity}
Injectivity of $I$ off the Fuchsian locus already follows from the above estimates.
\begin{corollary}\label{cor:injectivity_off_the_Fuchsian_locus}
  Let $g_0\in\cCC^{\nf}$ and $g_1\in\cCC$ such that $I(g_0)=I(g_1)$, then $g_0=g_1$.
\end{corollary}

\begin{proof}
  Let $\cK\coloneqq\{g_0\}$ and choose some $r_0>0$ such that $\cK_{2r_0}$ is compact in $\cCC^{\nf}$. Let $a_1,a_2>0$ be given by \Cref{lm:hessian} for $\cK_{2r_0}$.

  Since $I(g_0)=I(g_1)$ and because $I_k\to I$ as $k\to -1$ (\Cref{lem:covector_limit}), we have $d_{\WP}(I_k(g_0),I_k(g_1))\to 0$.

  Fix $r\in (0,r_0)$, then there exists $\delta_r>0$ for which the conclusions of \Cref{lm:integrated} hold. For $k$ sufficiently close to $-1$, we then have $d_{\WP}(I_k(g_0),I_k(g_1))<\delta_r$, hence \Cref{lm:integrated}(1) yields $d_{\cCC}(g_1,g_0)<2r$. Since $r\in (0,r_0)$ was arbitrary, this proves $g_0=g_1$.
\end{proof}

\begin{proposition}\label{prop:injectivity_Fuchsian}
    The restriction $I\restr{\cF}\colon\cF\to\cT_{\partial M}$ has finite fibres.
\end{proposition}
\begin{proof}
  Fix a marked hyperbolic metric $m$ on $\partial M$ and let $g\in\cF$ satisfy $I(g)=[m]$. Write $p\colon \partial C(g)\to C(g)$ for the projection described in \Cref{sc:Fuchsian_structures}. If the intrinsic boundary $\partial_i C(g)$ of $C(g)$ is empty, the retraction from the conformal boundary to the abstract boundary of the core is conformal. Thus $c(g)$ is the conformal class of $m$, which determines $g$ by \Cref{tm:ahlfors_bers}.

  Suppose now that $\partial_i C(g)\neq\emptyset$. Reflection of $\HH^3$ about the plane containing $\CH(\Lambda_g)$ descends to a self-isometry of $\partial C(g)$ that exchanges the two normal directions over each point of the intrinsic interior of $C(g)$, and fixes precisely $p^{-1}(\partial_i C(g))$. Via the marking isometry from $(\partial M,m)$ to $\partial C(g)$, this fixed set gives a geodesic simple multicurve $B_g$ on $(\partial M,m)$. There are only finitely many possibilities for $B_g$, since $(\partial M,m)$ has a finite isometry group~\cite[Theorem 7.4]{MR2850125}. For each such multicurve, grafting $m$ along $B_g$ with weight $\pi$ on each component determines the projective structure $Z(g)$~\cite{MR0903852,MR2497780}, hence its conformal class $c(g)$ and, by \Cref{tm:ahlfors_bers}, the marked structure $g$. The fibre is therefore finite.
\end{proof}

We are finally able to conclude the proof of the main result.

\thmInduced*

The proof follows from injectivity off the Fuchsian locus (\Cref{cor:injectivity_off_the_Fuchsian_locus}) and finiteness of fibres on the Fuchsian locus (\Cref{prop:injectivity_Fuchsian}), combined with the following lemma, similar to \cite[II.5, Proposition 13]{MR0872468}.

\begin{lemma}\label{lem:fibres_with_compact_connected_component}
    Let $X,Y$ be topological manifolds of the same dimension and \[(f_n\colon X\to Y)_{n\in\N}\] a sequence of homeomorphisms converging uniformly on compacts to a continuous map $f\colon X\to Y$. If a fibre $f^{-1}(y)$, for some $y\in Y$, contains a compact connected component $C$ open in the fibre, then $f^{-1}(y)=C$.

    In particular, every nonempty discrete fibres of $f$ is a singleton.
\end{lemma}
\begin{proof}
    Write $F\coloneqq f^{-1}(y)$ and suppose, for the sake of contradiction, that there exists $x\in F$ with $x\not\in C$. Let $U\subset X$ be a relatively compact neighborhood of $C$, with $x\not\in\overline{U}$ and $\partial U\cap F=\emptyset$. This exists since $C$ is open in $F$.

    In particular, $f(\partial U)$ is compact and does not contain $y$, hence we can choose disjoint open neighborhoods $V$ of $y$ and $W$ of $f(\partial U)$. Up to shrinking $V$, we can assume $V$ to be connected.

    By uniform convergence on compacts, for $n$ large enough, one has $f_n(\partial U)\subset W$ and $f_n(C\cup\{x\})\subset V$. But $f_n$ is a homeomorphism, hence $f_n^{-1}(V)$ is a connected open subset of $X$ containing $C\cup\{x\}$ but disjoint from $\partial U$. Then
    \[
        f_n^{-1}(V)=(f_n^{-1}(V)\cap U) \cup (f_n^{-1}(V)\cap X\smallsetminus\overline{U}),
    \]
    with $C\subset f_n^{-1}(V)\cap U$ and $x\in f_n^{-1}(V)\cap X\smallsetminus\overline{U}$, contradicting connectedness of $f_n^{-1}(V)$.
\end{proof}

\begin{proof}[Proof of \Cref{tm:induced}]
  Let $F$ be a nonempty fibre of $I$. If $F$ meets $\cCC^{\nf}$, then $F$ is a singleton by \Cref{cor:injectivity_off_the_Fuchsian_locus}. Otherwise, $F\subset\cF$, so $F$ is finite by \Cref{prop:injectivity_Fuchsian}. Since the homeomorphisms $I_k$ converge to $I$ uniformly on compacts as $k\to -1$ (\Cref{lem:covector_limit}), \Cref{lem:fibres_with_compact_connected_component} implies that $F$ is again a singleton. Thus $I$ is injective and, by invariance of domain, an open embedding.

  Properness follows directly from the fact that, for all $g\in\cCC$, the induced metric $I(g)$ and the conformal boundary $c(g)$ are uniformly bilipschitz, with Lipschitz constant $K(\iota(I(g)))$ depending only on the injectivity radius of $I(g)$. For incompressible boundary, the constant is actually absolute and this is a Sullivan's convex hull theorem~\cite{MR0903852}; for compressible boundary, is it a result of Bridgeman and Canary~\cite{MR1956842}. Let $(g_n)_{n\in\N}$ be a sequence in $\cCC$ such that $I(g_n)\to m\in\cT(\partial M)$. Then, $I(g_n)$ have injectivity radius uniformly bounded from below, say by $\iota>0$. Thus, by the aforementioned property, the conformal boundaries $c(g_n)$ stay in a compact region of $\cT(\partial M)$. By \Cref{tm:ahlfors_bers}, so does the sequence $(g_n)_{n\in\N}$, hence, up to passing to a subsequence, we have $g_n\to g\in\cCC$ and $I(g)=m$ by continuity of $I$.

  This shows that $I$, as a proper open embedding in a connected space, is a homeomorphism.
\end{proof}


%% file: induced5.tex
\section{Infinitesimal rigidity for convex cores}
\label{sc:infinitesimal}

The goal of this section is to apply the estimates from \Cref{sc:estimates} to deduce infinitesimal rigidity off the Fuchsian locus.

\subsection{The 1-form associated to $dV^*$ for the convex core}

In this section, we deduce that the second point of \Cref{lm:integrated} still holds at the limit $k\to -1$. That lemma concerns the differential of $\cV^*_k=V_k^*\circ J_k:\cT_{\partial M}\to\R$. By \Cref{tm:induced}, the function $V^*\circ I^{-1}$ is also defined on $\cT_{\partial M}$. We express the limiting 1-form directly in terms of $g$ and its bending lamination.

For each $\mu\in\cML_{\partial M}$, its length function $L_{\mu}\colon\cT_{\partial M}\to\R$ is real-analytic~\cite{MR787659}.

\begin{definition} \label{def:core_covector} 
    For $g\in\cCC$, we define
    \begin{equation*}
        \vartheta(g)\coloneqq -\tfrac{1}{2}\big(dL_{\beta(g)}\big)_{I(g)}\in T^*_{I(g)}\cT_{\partial M}.
    \end{equation*}
    This defines a map $\vartheta\colon\cCC\longrightarrow T^*\cT_{\partial M}$.
\end{definition}

By the dual Schl\"afli formula~\cite{MR2569616,MR4855763}, we have $dV^*=\vartheta\circ dI$ on $\cCC^{\nf}$. Moreover,
\begin{equation*}
  \vartheta=-\tfrac12\,dL\circ\Gr^{-1}\circ Z~,
\end{equation*}
where $Z\colon\cCC\to\cCP_{\partial M}$ is the map of \Cref{sc:conformal_boundary}, which embeds $\cCC$ as a complex submanifold of $\cCP_{\partial M}$, $\Gr\colon\cT_{\partial M}\times\cML_{\partial M}\to\cCP_{\partial M}$ is Thurston's grafting homeomorphism, and $dL\colon\cT_{\partial M}\times\cML_{\partial M}\to T^*\cT_{\partial M}$ is defined by $dL(m,\lambda)=(dL_\lambda)_m$. Indeed, $\Gr^{-1}\circ Z=(I,\beta)$, see e.g.~\cite{MR2497780}, and \Cref{sc:Fuchsian_structures} for Fuchsian $g$. It is proved in \cite{MR2569616} that $dL\circ\Gr^{-1}$ is $C^1$. The following statement is a consequence.



\begin{lemma}\label{lem:covector_C1}
    The map $\vartheta\colon\cCC\to T^*\cT_{\partial M}$ is $C^1$.
\end{lemma}

For each $k$, consider the level-$k$ covector
\begin{equation}\label{eq:level_k_covector}
    \vartheta_k\coloneqq d\cV_k^*=d(V_k^*\circ J_k):\cT_{\partial M}\to T^*\cT_{\partial M}~.
\end{equation}
The following is a direct consequence of a result of Mazzoli~\cite[Theorem A]{MR4855763}.

\begin{lemma}[Mazzoli~\cite{MR4855763}]\label{lem:covector_limit}
    As $k\to -1$, the maps 
    \begin{equation*}
      \vartheta_k\circ I_k\colon\cCC\to T^*\cT_{\partial M}
    \end{equation*}
    converge uniformly on compacts to the map $\vartheta$. In particular, $I_k\to I$ uniformly on compacts.
\end{lemma}
  
\begin{proof}
    In~\cite{MR4855763}, Mazzoli considers similar maps, not on $\cCC$, but on the space $\cE_{\partial M}$ of hyperbolic end structures on $\partial M$, considered up to isotopy. There is a natural homeomorphism $p\colon\cE_{\partial M}\to\cCP_{\partial M}$~\cite{MR1180262}. Those hyperbolic ends are foliated by $k$-surfaces~\cite{MR1180262}, for $k$ varying in $(-1,0)$, and Labourie proved that the map
    \begin{equation*}
        \widehat{\Psi}_k\colon\cE_{\partial M}\to\cT_{\partial M}\times\cT_{\partial M}\colon E\mapsto (I_k(E),\III_k(E))
    \end{equation*}
    is a homeomorphism, where $I_k(E)$, resp.\ $\III_k(E)$, is the first, resp.\ third, fundamental form of the $k$-surface in $E$, rescaled to be hyperbolic.
    
    More precisely, let
    \begin{equation*}
      \begin{array}[h]{cccc}
        \Psi_k: & \cE_{\partial M} & \to & T^*\cT_{\partial M}\\
        & E & \mapsto  & (I_k(E),\eta_k(E))
      \end{array}
    \end{equation*}
    with
    $$ \eta_k(E)\coloneqq\tfrac{-\sqrt{1+k}}{k}\big(d\cL_{\III_k(E)}\big)_{I_k(E)}~, $$
    where $\cL$ is the Labourie functional, see~\cite[Definition 1.1]{cyclic2}. By~\cite[Theorem A]{MR4855763}, as $k\to -1$, $\Psi_k$ converge uniformly on compacts to the map
    \[
        \Psi_{-1}\colon\cE_{\partial M}\xrightarrow{p}\cCP_{\partial M}\xrightarrow{\Gr^{-1}}\cT_{\partial M}\times\cML_{\partial M}\xrightarrow{dL}T^*\cT_{\partial M}.
    \]

    Given $g\in\cCC$, let $E(g)\in\cE_{\partial M}$ be the associated hyperbolic end structure, so that $I_k(E(g))=I_k(g)$, $\III_k(E(g))=\III_k(g)$, and $p(E(g))=Z(g)$. By \cite[proof of Theorem~4.7]{MR4855763},\footnote{In \cite{MR4855763}, $I_k$ and $\III_k$ denote the unrescaled first and third fundamental forms. Here, they denote their hyperbolic rescalings.}
    \begin{equation*}
        (dV_k^*)_g
        =-\tfrac12\eta_k(E(g))\circ(dI_k)_g.
    \end{equation*}
    Since $I_k$ is a diffeomorphism, the chain rule and \eqref{eq:level_k_covector} give
    \begin{equation*}
        \vartheta_k(I_k(g))=-\tfrac12\eta_k(E(g)).
    \end{equation*}

    Therefore, the compact convergence $\Psi_k\to\Psi_{-1}$ above implies that $\vartheta_k\circ I_k$ converge uniformly on compacts to $\vartheta$. The convergence on compacts $I_k\to I$ follows by postcomposing with the projection $T^*\cT_{\partial M}\to\cT_{\partial M}$; see also~\cite{MR3704814,MR3035326,MR4855763}.
\end{proof}

We can now prove the key lemma, as a limit of \Cref{lm:integrated}.

\lemLimit*

\begin{proof}[Proof of \Cref{lm:limit}]
  Let $\cK\subset\cCC^{\nf}$ be a compact neighborhood of $g_0$, let $r>0$ be such that $\cK_{2r}$ is compact, and let $a_1$, $a_2$ and $\delta$ be given by \Cref{lm:integrated}. Let $\rho\in(0,\delta/2)$ be such that the closed Weil--Petersson ball $\mathcal B$ of radius $\rho$ centered at $I(g_0)$ is geodesically convex. By the convergence $I_k\to I$ on compacts, there exist a neighborhood $U\subset\cK$ of $g_0$ and $k_0\in(-1,-\frac12]$ such that $I_k(U)\subset\mathcal B$ for all $k\in(-1,k_0)$. So $d_{\WP}(I_k(g_1),I_k(g_2))<\delta$ for all $g_1,g_2\in U$ and $k\in(-1,k_0)$.


  Fix $g_1,g_2\in U$ and $\gamma$ as in the statement. For $k\in (-1,k_0)$, let $\gamma_k\colon [0,1]\to\cT_{\partial M}$ be the constant-velocity Weil--Petersson geodesic joining $I_k(g_1)$ to $I_k(g_2)$. For each $k\in (-1,k_0)$, \Cref{lm:integrated} gives
  \begin{equation}\label{eq:proof_lemma_limit}
    \begin{aligned}
      a_1 d_{\cCC}(g_1,g_2)^2&\leq d\cV^*_k(I_k(g_2))(\dot\gamma_k(1))-d\cV^*_k(I_k(g_1))(\dot\gamma_k(0))\\
                             &\qquad+a_2\,d_{\WP}(I_k(g_1),I_k(g_2))^2.
    \end{aligned}
  \end{equation}
  As the Weil--Petersson metric is negatively curved \cite{wolpert-chern}, geodesics smoothly depend on their endpoints, when $k\to -1$, we have $\gamma_k\to\gamma$ in $C^1$, hence $\dot\gamma_k\to\dot\gamma$. Also, as $k\to -1$,
  \begin{equation*}
    d\cV_k^*(I_k(g_i))=\vartheta_k(I_k(g_i))\longrightarrow\vartheta(g_i)
  \end{equation*}
  by \Cref{lem:covector_limit}, for $i=1,2$. Thus, \eqref{eq:proof_lemma_limit} yields the desired inequality at the limit $k\to -1$.
\end{proof}

\subsection{Infinitesimal rigidity off the Fuchsian locus}\label{sc:infinitesimal_rigidity_off_Fuchsian}

We can now prove the second main result of this paper.

\thmInf*

\begin{proof}
    By \Cref{tm:induced}, it suffices to show that $I$ is a local diffeomorphism off $\cF$.

    Fix $g\in\cCC^{\nf}$ and let $U,a_1,a_2$ be given by \Cref{lm:limit}. We prove that $\ker(dI)_g=\{0\}$.

    Suppose that there exists $u\in\ker(dI)_g, u\neq 0$. Choose a smooth curve $(g_t)_{t\in [0,t_0]}$ in $U$ with $g_0=g$ and $\dot g_0=u$. By \Cref{pr:metric}, $d_{\cCC}$ is locally bi-Lipschitz equivalent to a smooth Riemannian distance. Therefore, since $\dot{g}_0=u\neq 0$, there exists $c>0$ such that
    \begin{equation}
        d_{\cCC}(g,g_t)\geq ct
    \end{equation}
    for $t>0$ sufficiently small.

    Choose normal coordinates $x=(x^1,\dots,x^N)$ for the Weil--Petersson metric centered at $I(g)$ (see~\cite[p.\ 131-133]{MR3887684}), and write $x_t\coloneqq x(I(g_t))$. Write also
    \begin{equation*}
        \vartheta(g_t)=\sum_{j=1}^N b_t^j dx^j\restr{I(g_t)}.
    \end{equation*}
    Since $(dI)_{g}(u)=0$, $\vartheta$ is $C^1$ (\Cref{lem:covector_C1}) and $I$ is $C^1$ (\cite{MR1678469}), we have
    \begin{equation}\label{eq:proof_infinitesimal_rigidity_asymptotic}
        x_t=o(t),\qquad b_t-b_0=O(t),\qquad d_{\WP}(I(g),I(g_t))=o(t),
    \end{equation}
    as $t\to 0^+$.
    
    For all sufficiently small $t$, let $\gamma_t\colon [0,1]\to\cT_{\partial M}$ be the constant-velocity Weil--Petersson geodesic from $I(g)$ to $I(g_t)$, contained in the normal coordinate chart. Since $x$ are normal coordinates (\cite[Proposition 5.24(c)]{MR3887684}), we have
    \begin{equation*}
        x(\gamma_t(s))=s x_t,\qquad\text{for all }s\in [0,1].
    \end{equation*}
    Therefore,
    \begin{equation*}
        \vartheta(g_t)(\dot{\gamma}_t(1))-\vartheta(g)(\dot{\gamma}_t(0))=\sum_{j=1}^N(b^j_t-b^j_0)x^j_t=o(t^2),
    \end{equation*}
    by \eqref{eq:proof_infinitesimal_rigidity_asymptotic}. Therefore, \Cref{lm:limit} combined with the above approximations yields, for $t$ small enough,
    \begin{align*}
        a_1c^2t^2&\leq a_1 d_{\cCC}(g,g_t)^2\leq\vartheta(g_t)(\dot\gamma_t(1))-\vartheta(g)(\dot\gamma_t(0))+a_2d_{\WP}(I(g),I(g_t))^2\\&=o(t^2),
    \end{align*}
    a contradiction.

    Therefore, $(dI)_g$ is injective. Since $I$ is a map between manifolds of equal dimension, it is a $C^1$ local diffeomorphism at $g$ by the inverse function theorem.
\end{proof}


%% file: induced6.tex
 \section{Application to bending laminations}
\label{sc:bending}

By \Cref{tm:C1}, hyperbolic structures on $M$ are infinitesimally rigid with respect to their induced metric, away from the Fuchsian locus. The goal of this section is to prove infinitesimal rigidity with respect to their bending lamination. The bending map
\begin{equation*}
    \beta\colon\cCC^{\nf}\longrightarrow\cML_{\partial M}
\end{equation*}
sends a metric $g\in\cCC^{\nf}$ to its bending measured lamination $\beta(g)$.

While $\cML_{\partial M}$ has no natural smooth structure, it has a natural piecewise linear structure. At each point $\alpha\in\cML_{\partial M}$, it has a \emph{tangent space} $T_{\alpha}\cML_{\partial M}$, which Bonahon~\cite{MR1432054} describes as a union of closed convex cones in the spaces $\cH(\lambda)$ of transverse H\"older distributions, for varying geodesic laminations $\lambda$ containing the support of $\alpha$. When $\alpha$ has maximal support, $T_{\alpha}\cML_{\partial M}$ is a genuine vector space, but in general it is a union of cones (that correspond to the faces of the piecewise linear structure of $\cML_{\partial M}$): it admits scalar multiplication by nonnegative numbers, but only addition of vectors contained in the same cone. See the works of Bonahon for more details~\cite{MR1413855,MR1432054}.

Bonahon shows that $\beta$ is \emph{tangentiable}~\cite{MR1678469}: at a point $g\in\cCC^{\nf}$, the \emph{tangent map} $T_g\beta\colon T_g\cCC^{\nf}\to T_{\beta(g)}\cML_{\partial M}$ is a continuous positively homogeneous map that describes the first-order variation of $\beta$ at $g$.

\thmInfBend*

Infinitesimal rigidity does not extend to Fuchsian structures $g\in\cF$, as $T_g\beta$ vanishes on $T_g\cF\subset T_g\cCC$.

The proof of \Cref{tm:infinitesimal_rigidity_bending} directly follows from injectivity of $(dI)_g$ (\Cref{tm:C1}) and from the work of Bonahon, who showed that variations of $I$ and of $\beta$ correspond to the real and imaginary parts of the holomorphic shear-bend coordinates~\cite{MR1413855}. That strategy has also been used by Prosanov~\cite{prosanov2022hyperbolic} to obtain infinitesimal rigidity in the case of polyhedral convex cores (i.e.\ rational bending lamination), for which global uniqueness with respect to the bending lamination had been established by Bonahon and Otal~\cite{MR2144972}.

\subsection{Complex rotation}
Let us recall Bonahon's notation~\cite[\S 4]{MR1678469}. Let $S_j$, $1\leq j\leq n$, denote the connected components of $\partial M$. Let $\cR_{\partial M}$ equal $\prod_{j=1}^n\cR_{S_j}$, where $\cR_{S_j}$ is the $\PSL_2(\C)$-character variety of $\pi_1(S_j)$, and $\cR_M$ that of $\pi_1(M)$. Thurston's grafting parameterization, postcomposed by holonomy, is a local homeomorphism
\begin{equation*}
    \varphi\colon\cT_{\partial M}\times\cML_{\partial M}\longrightarrow\cR_{\partial M},
\end{equation*}
which is locally bitangentiable~\cite{MR1678469}.
The holonomy map $\hol\colon\cCC\to\cR_M$, as a local homeomorphism, endows $\cCC$ with a natural complex structure with complex rotation denoted $J\colon T\cCC\to T\cCC$. Let $R\colon\cCC\to\cR_{\partial M}$ be the composition of $\hol$ with the restriction $\cR_M\to\cR_{\partial M}$. Since $J$ is induced from the complex structure on the character variety,
\begin{equation}\label{eq:R_compatible_with_complex_rotation}
    dR\circ J=i dR.
\end{equation}
Also, one has
\begin{equation}\label{eq:grafting_and_holonomy}
    R=\varphi\circ (I,\beta).
\end{equation}

\begin{proof}[Proof of \Cref{tm:infinitesimal_rigidity_bending}]
    Let $g\in\cCC^{\nf}$, write $\rho\coloneqq R(g)$ and $(m,b)\coloneqq (I,\beta)(g)$. Following \cite[Proof of Proposition 12]{MR1678469}, $T_{(m,b)}\varphi$ restricts to continuous bijections\footnote{As Bonahon points out, $B_{(m,b)}$ induces a real-linear structure on $T_{b}\cML_{\partial M}$ that depends only on $m$, and for which $A_{(m,b)}$ and $B_{(m,b)}$ become real-linear isomorphisms.}
    \begin{align*}
        A_{(m,b)}&\colon T_m\cT_{\partial M}\cong T_m\cT_{\partial M}\times 0\longrightarrow P_{\rho},\\
        B_{(m,b)}&\colon T_{b}\cML_{\partial M}\cong 0\times T_{b}\cML_{\partial M}\longrightarrow i P_{\rho},
    \end{align*}
    where $P_{\rho}\subset T_{\rho}\cR_{\partial M}$ is a real-linear subspace and $P_{\rho}\oplus iP_{\rho}=T_{\rho}\cR_{\partial M}$. Thus, for any $(u,\xi)\in T_{m}\cT_{\partial M}\times T_b\cML_{\partial M}$, the tangent map of $\varphi$ decomposes as
    \begin{equation}\label{eq:decomposition_real_imaginary_grafting}
        T_{(m,b)}\varphi(u,\xi)=A_{(m,b)}(u)+B_{(m,b)}(\xi)\in P_{\rho}\oplus iP_{\rho}.
    \end{equation}
    Applying the chain rule (which follows, e.g., from \cite[\S 1(ii)]{MR1678469}) to \eqref{eq:grafting_and_holonomy} yields, for all $v\in T_g\cCC$,
    \begin{align*}
        (dR)_g(v)=A_{(m,b)}\big((dI)_g(v)\big)+B_{(m,b)}\big(T_{g}\beta(v)\big)
    \end{align*}
    Then, \eqref{eq:R_compatible_with_complex_rotation} and the decomposition \eqref{eq:decomposition_real_imaginary_grafting} give
    \begin{equation*}
        A_{(m,b)}\circ (dI)_g\circ J=i B_{(m,b)}\circ T_g\beta,
    \end{equation*}
    hence, since $B_{(m,b)}$ is a bijection, we obtain
    \begin{equation*}
        T_g\beta=B^{-1}_{(m,b)}\circ (-i\cdot A_{(m,b)})\circ (dI)_g\circ J,
    \end{equation*}
    where each map on the right-hand-side is injective, by \Cref{tm:C1} for $(dI)_g$. Thus, $T_{g}\beta$ is injective. It is an open embedding since $T_{g}\beta$ is continuous, and surjective since $T_{g}\beta$ is positively homogeneous.
\end{proof}

\subsection{An alternative proof of global bending rigidity}

For each $k\in (-1,0)$, the map $\III_k\colon\cCC\to\cT_{\partial M}$, which assigns to a structure $g$ the induced third fundamental form on the $k$-surface $S_k\subset M$ rescaled to be hyperbolic, is an open embedding~\cite{MR2208419}. When $k\to -1$, we have $\III_k\to \beta$ in the length spectrum~\cite{MR3704814}. Using suitable rescaling and the Thurston's earthquake theorem~\cite{MR903860}, this yields a sequence of open embeddings $\beta_k\colon\cCC\to\cML_{\partial M}$ converging uniformly on compacts to $\beta$~\cite[Lemmas 4.3 and 4.9]{uniqueness}. By \Cref{lem:fibres_with_compact_connected_component} (whose hypotheses can be slightly weakened by only requiring each $f_n$ to be an open embedding, see~\cite[Proof of Theorem 4.6]{uniqueness}), fibres of $\beta\colon\cCC\to \cML_{\partial M}$ containing an isolated point are singletons. By \Cref{tm:infinitesimal_rigidity_bending}, this is the case for all fibres of $\beta\restr{\cCC^{\nf}}$, hence $\beta\restr{\cCC^{\nf}}$ is injective.

This yields an alternative proof of injectivity of $\beta\restr{\cCC^{\nf}}$ that does not use real-analyticity of the fibres (as we did in~\cite{uniqueness}), but infinitesimal rigidity instead.
